\documentclass[reqno,11pt]{amsart}
\usepackage{geometry}
\usepackage{mathtools,amssymb,amsthm,mathrsfs,color,lineno,paralist,graphicx,float}
\usepackage[colorlinks,
linkcolor=blue,
anchorcolor=green,
citecolor=blue, 
]{hyperref}
\usepackage{tikz}
\usepackage{graphicx}
\usepackage{longtable}
\usepackage{array}
\usepackage{booktabs}
\usepackage{comment}
\usetikzlibrary{shapes.geometric, arrows.meta, positioning, fit, backgrounds, shadows}
\usepackage{amsmath,amssymb}
\usetikzlibrary{arrows.meta}

\usepackage{enumitem}
\usepackage[T1]{fontenc}
\usepackage[utf8]{inputenc}
\usepackage{subfig} 
\usepackage[justification = centering, labelsep =period]{caption} 
\usepackage[mathcal]{eucal}

\usepackage{calc}
\usepackage{bm}
\usepackage{lmodern}
\IfFileExists{ulem.sty}{\usepackage{ulem}}{}
\hypersetup{hidelinks}
\definecolor{ARCreviewcolor}{RGB}{190,0,0}

\usepackage{calc}
\definecolor{bleu1}{RGB}{0,57,128}
\def\bleu1{\color{bleu1}}
\usepackage{etoolbox}
\patchcmd{\section}{\normalfont}{\normalfont \bleu1}{}{}
\patchcmd{\subsection}{\normalfont}{\normalfont \bleu1}{}{}
\patchcmd{\subsubsection}{\normalfont}{\normalfont \bleu1}{}{}

\date{}

\renewcommand{\leq}{\leqslant}
\renewcommand{\geq}{\geqslant}
\newcommand{\hide}[1]{}

\renewcommand{\emph}[1]{\textit{#1}}

\newtheorem{theorem}{Theorem}[section]
\newtheorem{corollary}{Corollary}[section]
\newtheorem{proposition}{Proposition}[section]
\newtheorem{lemma}{Lemma}[section]
\theoremstyle{definition}
\newtheorem{remark}{Remark}[section]
\newtheorem{definition}{Definition}

\newtheorem{conjecture}{Conjecture}[section]

\numberwithin{equation}{section}

\newcommand{\F}{{\mathbb F}}

\newcommand{\Q}{{\mathbb Q}}
\newcommand{\R}{{\mathbb R}}
\newcommand{\C}{\mathbb{C}}
\newcommand{\T}{{\mathbb T}}

\newcommand{\Z}{{\mathbb Z}}


\renewcommand{\leq}{\leqslant}
\renewcommand{\geq}{\geqslant}

\newcommand{\SL}{\mathrm{SL}}
\newcommand{\GL}{\mathrm{GL}}
\newcommand{\U}{\mathrm{U}}
\newcommand{\Sp}{\mathrm{Sp}}
\newcommand{\HSp}{\mathrm{HSp}}
\newcommand{\SO}{\mathrm{SO}}

\renewcommand{\emph}[1]{#1}

\title{Invariant Metrics and Almost Reducibility of Analytic Matrix Cocycles}

 \author{Duxiao Wang}
\address{Chern Institute of Mathematics and LPMC, Nankai University, Tianjin 300071, China}
\email{2542721099@qq.com}

 \author{Qi Zhou}
 \address{Chern Institute of Mathematics and LPMC, Nankai University, Tianjin 300071, China}
 \email{qizhou@nankai.edu.cn}

\date{}

\begin{document}

\begin{abstract}
We establish a quantitative equivalence between almost reducibility  and the existence of almost conformal Hermitian metrics for analytic one-frequency matrix cocycles. Both characterizations preserve the underlying group structure. The proof requires neither arithmetic conditions nor  KAM schemes. It combines geometric means of positive-definite matrices, structure-preserving holomorphic factorization on a strip, and a correction that restores periodicity using the geometry of compact Lie groups. We also obtain rigidity results showing
how integrable invariant metrics give rise to analytic almost
reducibility or exact analytic reducibility.
\end{abstract}
\maketitle

\section{Introduction}\label{sec:intro}

\subsection{Almost reducibility and invariant metrics}

Let $\mathbb G$ be a matrix subgroup of $\GL(d,\C)$ and $f$ a
homeomorphism of a compact metric space $X$. Given a continuous map
$A\colon X\to\mathbb G$, consider the linear cocycle
\[
 (x,v)\longmapsto(fx,A(x)v),\qquad (x,v)\in X\times\C^d.
\]
Write its $n$-th iterate as $(f^nx,A_n(x)v)$, where
$A_n(x)=A(f^{n-1}x)\cdots A(x)$ for $n\geq1$. Recall that
\begin{equation}\label{eq:cocycle}
 A_{n+\ell}(x)=A_n(f^\ell x)A_\ell(x),\qquad A_0=I_d,
 \qquad n,\ell\in\Z.
\end{equation}
In this paper we are concerned with the one-frequency analytic
case, i.e., $X=\T:=\R/\Z$, $f(x)=x+\alpha$, $\alpha\notin\Q$,
and $A$ is analytic. We denote the corresponding cocycle by
$(\alpha,A)$.

One basic problem in the theory of quasiperiodic cocycles is
reducibility. We say that a $\mathbb G$-valued analytic cocycle
$(\alpha,A)$ is \emph{reducible} if there is an analytic conjugacy
$B$ taking values in $\mathbb G$ (possibly on a double cover) such that
\[
 D_B A(x):=B(x+\alpha)^{-1}A(x)B(x)
\]
is constant. A cocycle is \emph{almost reducible} if the closure of
its analytic conjugacy class contains a constant in $\mathbb G$.
Reducibility is the analogue of Floquet theory for quasiperiodic
systems, while almost reducibility captures the regime where local theory, especially KAM theory, applies.

Avila's global theory \cite{avila-global} was a breakthrough in the study of
analytic one-frequency $SL(2,\R)$ cocycles. Avila, Jitomirskaya and Sadel
\cite{ajs} later extended this theory to higher dimensions. Set
\[
 \T_h=\{z\in\C/\Z:|\operatorname{Im}z|<h\},\qquad
 \widetilde{\T}_h=\{z\in\C:|\operatorname{Im}z|<h\}.
\]
Let $L_1(y)\geq\cdots\geq L_d(y)$ denote the Lyapunov exponents
of $(\alpha,A(\cdot+iy))$ and write
\[
 L^k(y)=\sum_{j=1}^k L_j(y)
       =\lim_{n\to\infty}\frac1n\int_{\T}
              \log\|\wedge^k A_n(x+iy)\|\,dx.
\]
The functions $L^k(y)$ are convex and piecewise affine. Define the accelerations by
\begin{equation}\label{eq:acceleration}
 \omega_\pm^k(\alpha,A_y)
 :=\frac{1}{2\pi}\partial_y^\pm L^k(y)
 \in\bigcup_{q=1}^d\frac1q\mathbb Z,
 \qquad 1\le k\le d,
\end{equation}
where the inclusion is the quantization of acceleration
\cite{avila-global,ajs}. We write $\omega^k:=\omega_+^k$ and
$\omega_{k,\pm}:=\omega_\pm^k-\omega_\pm^{k-1}$, where
$\omega_\pm^0:=0$.

For $\SL(2,\R)$ cocycles, it suffices to consider $L(y):=L^1(y)$.
The function $L(y)$ is even, and the acceleration
$\omega(\alpha,A):=\omega^1_+(\alpha,A)$ is an integer.
Avila's global theory distinguishes, outside uniform hyperbolicity,
the following three regimes: supercritical ($L(0)>0$), critical
($L(0)=0$, $\omega>0$) and subcritical ($L(0)=0$, $\omega=0$).
Equivalently, in the subcritical regime $L(y)$ vanishes on a
neighborhood of zero. The Almost Reducibility Conjecture (ARC)
asserts that a subcritical cocycle is analytically almost reducible.

Avila's proof of this conjecture \cite{avila,avila-kam} is a remarkable achievement and a cornerstone of the global theory. It applies
to all irrational frequencies and requires no perturbative
smallness assumption on the cocycle, thereby extending beyond the scope of perturbative KAM theory
\cite{eliasson,afk}. 
For Schr\"odinger cocycles with trigonometric-polynomial potentials,
Ge \cite{ge-arc} and Han--Schlag \cite{hs-arc} gave independent proofs of the ARC when
$\beta(\alpha)=0$, following the almost localization approach
introduced in \cite{aj-ar}.

In the context of the global theory of Avila, Jitomirskaya and
Sadel, J.~You \cite{you-kam,you-problems} proposed the following
higher-dimensional ARC.

\begin{conjecture}\label{conj:you}
Let $\alpha\notin\Q$ and $A\in C^\omega(\T,\mathbb G)$, with
$\mathbb G$ as in \eqref{eq:groups}.
If $\omega^k_+(\alpha,A)=\omega^k_-(\alpha,A)=0$
for every $1\leq k\leq d$, then $(\alpha,A)$ is analytically
almost reducible.
\end{conjecture}

Note that neither one-sided condition can be omitted in general:
the Lyapunov spectrum of a complex matrix cocycle need not be
even in $y$.

\subsubsection{Almost invariant metrics}
We solve this conjecture by characterizing almost reducibility in
terms of metrics. Recall that a continuous positive definite
Hermitian matrix function $G$ defines the fiberwise inner product
and norm
\[
 \langle u,v\rangle_{G,x}=u^*G(x)v,\qquad
 \|v\|_{G,x}^2=v^*G(x)v .
\]
The metric is invariant if $A(x)^*G(fx)A(x)=G(x)$.
Indeed, a conjugacy $B$ reducing the cocycle to a unitary-valued
cocycle gives the invariant metric
$G(x)=(B(x)^{-1})^*B(x)^{-1}$.
A unitary change of the orthonormal frame does not change this
metric. Instead of constructing the conjugacy directly, we first
look for an almost invariant metric.

\begin{definition}\label{def:metric}
Let $\alpha\in\R$ and let $A$ be one-periodic, continuous on
$\overline{\T_h}$ and holomorphic in $\T_h$. A continuous positive
definite Hermitian matrix function $G$ on $\overline{\T_h}$ has
\emph{distortion at most $\delta$} if
\begin{equation}\label{eq:almost}
 e^{-\delta}G(z)\leqslant A(z)^*G(z+\alpha)A(z)
                \leqslant e^\delta G(z)
 \qquad(z\in\overline{\T_h}).
\end{equation}
Here the order is that of Hermitian forms. The metric is invariant
if $\delta=0$. The cocycle admits almost invariant metrics on
$\overline{\T_h}$ if, for each $\delta>0$, it admits a metric
of distortion at most $\delta$ on this same strip.
\end{definition}

We consider the following groups $\mathbb G$. Put
$K=\mathbb G\cap\U(d)$ and $q=\chi(\mathbb G)$:
\begin{equation}\label{eq:groups}
\begin{array}{c|l}
 \chi & \mathbb G\\ \hline
 1 & \GL(d,\C),\ \SL(d,\C),\ \Sp(d,\C),\ \Sp(d,\R),\\
   & \HSp(d),\ \U(d),\ \SL(2,\R),\ \SO(2)\\
 2 & \GL(d,\R),\ \SL(d,\R),\ \SO(d)
       \quad(d\ne2\text{ for the last two groups}).
\end{array}
\end{equation}

In the symplectic cases $d$ is even, $J$ is the standard symplectic
matrix, and $\HSp(d)=\{S\in\GL(d,\C):S^*JS=J\}$.
Put $q\T=\R/q\Z$ and denote by $C_h^\omega(q\T,\mathbb G)$
the space of $q$-periodic matrix functions continuous on the
closed strip, holomorphic in its interior, and $\mathbb G$-valued
on the real axis. With $\|\cdot\|_h$ the supremum operator norm,
set $m_h(X)=\max\{1,\|X\|_h,\|X^{-1}\|_h\}$.

\begin{theorem}\label{thm:metric}
Let $\alpha\in\R$, $A\in C_{h_0}^\omega(\T,\mathbb G)$ and
$0<h<h_0$. There are constants $C,\varepsilon_*>0$, depending only
on $\mathbb G,\alpha,h,h_0$, such that the following assertions hold
for $0\leq\varepsilon<\varepsilon_*$.
\begin{enumerate}
\item If $B\in C_h^\omega(q\T,\mathbb G)$ and $U\in K$ satisfy
\begin{equation}\label{eq:reverse}
 \|B(x+\alpha)^{-1}A(x)B(x)-U\|_h\leq\varepsilon ,
\end{equation}
then there is a one-periodic continuous Hermitian metric $G$ on
$\overline{\T_h}$ of distortion at most $4\varepsilon$, with
$G(x)\in\mathbb G$ for real $x$ and $m_h(G)\leq m_h(B)^2$.
\item If a one-periodic continuous Hermitian metric $G$ on
$\overline{\T_{h_0}}$ has distortion at most $\varepsilon$, then
there exist $B\in C_h^\omega(q\T,\mathbb G)$ and $U\in K$ such that
\begin{equation}\label{eq:forward}
 \|B(x+\alpha)^{-1}A(x)B(x)-U\|_h\leq C\varepsilon,\qquad
m_h(B)\leq C\,m_{h_0}(G)^{\beta_{\mathbb G}}.
\end{equation}
\end{enumerate}
Here $\beta_{\mathbb G}=1-1/d$ for $\SL(d,\R)$ and
$\SL(d,\C)$, and $\beta_{\mathbb G}=1/2$ otherwise.
\end{theorem}

Theorem~\ref{thm:metric} gives the equivalence between the
existence of almost invariant metrics on a fixed strip and analytic
almost reducibility to a constant in $K$ (on the indicated cover,
with a possible loss of strip width).
To obtain a fixed constant, take a convergent subsequence of the
matrices in $K$. For $\varepsilon=0$, we get exact reducibility.

\subsubsection{Almost conformal metrics.}

The above metric is adapted to the case of zero Lyapunov exponents.
In general one may ask for a metric in which the norm on each
invariant summand is multiplied, up to small error, by the
exponential of its Lyapunov exponent. This is the idea of Bochi
and Navas \cite[Corollary~2.1 and Theorem~2.3]{bn} in the continuous
setting. The question here is whether the same rates can be
prescribed uniformly on a complex strip.

Let $\ell_1>\cdots>\ell_r$ be the distinct Lyapunov exponents
of $(\alpha,A)$ on the real axis, of multiplicities
$d_1,\ldots,d_r$. Then we have the following:

\begin{definition}\label{def:conformality}
We say that $(\alpha,A)$ is \textit{almost conformal with the
prescribed dilations $e^{\ell_j}$} on $\overline{\T_s}$ if there is a continuous
splitting $\C^d=\bigoplus_{j=1}^r E_j(z)$ on $\overline{\T_s}$, with
$\dim E_j=d_j$ and $A(z)E_j(z)=E_j(z+\alpha)$, such that for
every $\delta>0$ there is a continuous Hermitian metric $G=G_\delta$
making the summands orthogonal and satisfying
\begin{equation}\label{eq:rates}
 e^{\ell_j-\delta/2}\|v\|_{G,z}
 \leqslant \|A(z)v\|_{G,z+\alpha}
 \leqslant e^{\ell_j+\delta/2}\|v\|_{G,z}
 \qquad(v\in E_j(z)).
\end{equation}
\end{definition}

In other words, $e^{-\ell_j}A|_{E_j}$ has distortion at most
$\delta$ in this metric. Note that the invariant splitting does
not depend on $\delta$. We put $p=\chi(\mathbb G)$ when all
Lyapunov exponents vanish. Otherwise $p=2$ for $\GL(d,\R)$,
$\SL(d,\R)$ and $\Sp(d,\R)$, and $p=1$ for the other groups.

\begin{theorem}\label{thm:normal}
For $\alpha$ and $A$ as above, the following are equivalent.
\begin{enumerate}
\item $(\alpha,A)$ is almost conformal with the prescribed dilations
$e^{\ell_j}$ on every $K_s$, $0<s<h_0$.
\item There exists a normal constant $C_*\in\mathbb G$ such that
for every $0<h<h_0$ there are $B_n\in C_h^\omega(p\T,\mathbb G)$
with
$ \lim_{n\to\infty}\|B_n(x+\alpha)^{-1}A(x)B_n(x)-C_*\|_h=0 .$
\end{enumerate}
The eigenvalue moduli of $C_*$ are necessarily $e^{\ell_j}$ with
multiplicities $d_j$.
\end{theorem}

Let us comment on Theorems~\ref{thm:metric} and~\ref{thm:normal}.
There is considerable freedom in choosing the metric: it need
only be continuous and need not belong to the structure group.
For fixed $\delta$, \eqref{eq:almost} is linear in $G$.
More importantly, the error in \eqref{eq:forward} depends on the
distortion and not on the size of $G$ or its inverse (with the
group, frequency and strip widths fixed).
The usual approaches to almost reducibility are based on KAM theory
\cite{ds,eliasson,eliasson-ar,krikorian-compact,fk,afk,hy,chavaudret-kar,gyz-gaps}
or almost localization via Aubry duality
\cite{aj-ar,avila-ac,lyzz-gaps,hs-arc}. Both require an analysis
of resonances. In the proof of our theorems there is no
small-divisor estimate, nor do we use the Schr\"odinger form
or a special low-dimensional group structure.
It suffices to construct almost invariant (or almost conformal)
metrics on the strip. The applications below come from different
ways of constructing such metrics. It is our naive hope that almost invariant (or almost conformal)
metrics will play an important role in the study of quasiperiodic dynamics and quasiperiodic operators.

\subsection{Higher-dimensional almost reducibility}

We now solve Conjecture~\ref{conj:you}. In fact, we obtain
strong almost reducibility within the original structure group.

\begin{corollary}\label{cor:subcritical}
Let $\alpha \in \R \backslash \Q$ and let $A\in C^\omega(\T,\mathbb G)$
extend holomorphically to $\T_{h_0}$, where $h_0>0$.
Suppose that
\begin{equation}\label{eq:all-accelerations}
 \omega^{(k)}\bigl(\alpha,A(\cdot+iy)\bigr)=0
 \qquad (1\leqslant k\leqslant d,\quad |y|<h_0).
\end{equation}
Then there exists a normal constant $C_*\in\mathbb G$ such that for every
$0<h<h_0$ there are $B_n\in C_h^\omega(p\T,\mathbb G)$ with
$ \lim_{n\to\infty}\|B_n(x+\alpha)^{-1}A(x)B_n(x)-C_*\|_h=0.$
\end{corollary}

\medskip
Let us first explain why almost reducibility is of interest in
spectral theory. Consider the quasiperiodic Schr\"odinger operator
and its associated cocycle
\[
 (H_xu)_n=u_{n+1}+u_{n-1}+v(x+n\alpha)u_n,\qquad
 S_E(x)=\begin{pmatrix}E-v(x)&-1\\1&0\end{pmatrix},
\]
where $\alpha\notin\Q$ and $v\colon\T\to\R$ is analytic.
The spectral problem is related to the dynamics of
$(\alpha,S_E)$, whose Lyapunov exponent and acceleration
are denoted by $L(E)=L_1(\alpha,S_E)$ and
$\omega(E)=\omega(\alpha,S_E)$, respectively.

Take the almost Mathieu operator ($v(x)=2\lambda\cos(2\pi x)$)
as an example. Almost reducibility, together with quantitative
Aubry duality, was used to prove purely absolutely continuous
spectrum for every phase when $|\lambda|<1$ \cite{avila-ac,aj-ar},
thus answering Simon's sixth problem \cite{simon-problems}.
It also gives the sharp arithmetic transition from purely
singular continuous spectrum when $1<|\lambda|<e^{\beta(\alpha)}$
to Anderson localization for almost every phase when
$|\lambda|>e^{\beta(\alpha)}$ \cite{ayz-transition,jit-arith},
and the noncritical Dry Ten Martini theorem \cite{ayz-dry},
after the solution of the Ten Martini Problem in \cite{aj-ten}.
For Diophantine frequencies, quantitative reducibility gives
sharp asymptotics of the gaps \cite{lyzz-gaps,gyz-gaps}.
In Avila's global theory, almost reducibility is one of the main
ingredients in the proof that typical analytic one-frequency
Schr\"odinger operators have no singular continuous component
\cite{avila-kam}.

Although the Schr\"odinger cocycle is two-dimensional, the
higher-dimensional ARC is relevant through Aubry duality.
Writing $\widehat v_j$ for the Fourier coefficients of $v$, we
have the dual operator
\[
 (\widehat H_\theta u)_n=
 \sum_{j\in\Z}\widehat v_j u_{n+j}
       +2\cos(2\pi(\theta+n\alpha))u_n .
\]
When $v$ is a trigonometric polynomial of degree $m$, the dual
equation gives a $2m$-dimensional Hermitian-symplectic cocycle.
Ge, Jitomirskaya, You and Zhou \cite{gjyz} showed that at a
supercritical spectral energy of acceleration $k$, there are
exactly $2k$ zero Lyapunov exponents of the dual cocycle.
Moreover, Ge and Jitomirskaya \cite{gj} proved that the
corresponding center is analytic and that its Lyapunov exponents
vanish throughout a complex strip. For general analytic
potentials, even when the full dual transfer matrix is not
defined, their construction gives an intrinsic $2k$-dimensional
center.

For Type~I energies ($k=1$), the center is projectively real
\cite{gj}, and one can apply Avila's ARC after removing the
scalar phase. This is the dynamical basis of recent results:
sharp transitions in frequency and phase \cite{gj,flz-phase},
Cantor spectrum \cite{gjy-type,gjy-robust}, and the Dry Ten
Martini Problem \cite{lxz}. The intrinsic center also plays a role
in the supercritical Ten Martini problem beyond Type~I
\cite{gjy-supercrit}.
If $k>1$, one cannot use the two-dimensional result for the
full center cocycle. This is precisely where
Corollary~\ref{cor:subcritical} applies, and the spectral applications will be reported in a forthcoming paper.

\subsection{Almost reducibility within the structure group}

Another way to obtain almost invariant metrics is to start from
an almost reducible cocycle. In studying $\mathbb G$-valued
cocycles, it is often convenient to construct conjugacies
in $\GL(d,\C)$ first \cite{WXYZ}. Can one then obtain almost reducibility
within $\mathbb G$? This question is particularly delicate and important \footnote{Q.~Z. would like to thank R.~Krikorian for extensive
discussions on this point.} in the case
$\mathbb G=\HSp(d)$, in view of its potential applications to spectral
theory.

For exact reducibility, Chavaudret \cite{chavaudret} studied
this question for real general linear, special linear,
symplectic and orthogonal cocycles. For almost reducibility,
Chatal--Chavaudret--Eliasson \cite{cce-real} recently proved
a complex-to-real transfer in the $C^\infty$ category, under
a Diophantine condition and a strong approximation hypothesis.
We prove the following analytic version.

\begin{corollary}\label{cor:fixed}
Let $\alpha \in\R$ and $A\in C_{h_0}^\omega(\T,\mathbb G)$.
Fix $0<h<s\leqslant h_0$ and a diagonalizable matrix
$C\in\GL(d,\C)$. There are constants $K_0,\varepsilon_*>0$
depending only on $C,\mathbb G,\alpha,h,s$ with the following
property. Suppose that for some $0\leqslant\varepsilon<\varepsilon_*$
and $b\in\{1,2\}$ there is a conjugacy
$\widetilde B_\varepsilon\in C_{s}^\omega(b\T,\GL(d,\C))$ such that
\begin{equation}\label{eq:fixed-input}
 \| \widetilde B_\varepsilon(x+\alpha)^{-1}A(x) \widetilde B_\varepsilon(x) -C\|_{s}
 \leqslant\varepsilon.
\end{equation}
Then
there exist $B_\varepsilon\in C_h^\omega(p\T,\mathbb G)$
and a normal constant $C_\varepsilon\in\mathbb G$ with the same
eigenvalue moduli as $C$, counted with multiplicity, such that
\begin{equation}\label{eq:fixed-output}
 \|  B_\varepsilon(x+\alpha)^{-1}A(x)B_\varepsilon(x)  -C_\varepsilon\|_h\leqslant K_0\varepsilon,
 \qquad
m_h(B_\varepsilon)\leqslant K_0 m_s(\widetilde B_\varepsilon)^{2\beta_{\mathbb G}}.
\end{equation}
Here $p$ is given by the rule preceding Theorem~\ref{thm:normal},
with the logarithms of the eigenvalue moduli of $C$ in place of the
Lyapunov exponents.
\end{corollary}

After the first version of this paper, R.~Krikorian asked us whether
the method could ``shed new light on the phenomenon.'' His question
led us to reflect more deeply on the method, and it was through this
reflection that Theorem~\ref{thm:metric} took its present form.
In the following subsection, we would like to share some of our thoughts
on the interplay between dynamical rigidity, invariant metrics,
renormalization theory, and Avila's global theory.
It is our somewhat naive hope that this point of view may also
prove fruitful in the multifrequency renormalization theory.

\subsection{Rigidity and renormalization}
\label{sec:real-invariant-metric}

\begin{proposition}\label{prop:prescribed-metric}
Let $\alpha\in\mathbb R\setminus\mathbb Q$ and let
$A\in C^\omega(\mathbb T,\mathrm{SL}(2,\mathbb R))$ have degree zero.
Suppose that $G$ is a measurable positive definite real
symmetric matrix field with $\det G=1$ satisfying
\[
 A(x)^\top G(x+\alpha) A(x)=G(x)\quad\text{a.e.},\qquad
 \int_{\mathbb T}\operatorname{tr}G(x)\,dx<\infty .
\]
Then $(\alpha,A)$ is analytically almost reducible. 
Moreover, there exists $h>0$ such that for every $\varepsilon>0$ there is a continuous positive
definite Hermitian metric $G_\varepsilon$ on
$\overline{\mathbb T_{2h}}$, real on $\mathbb T$, such that
\begin{equation}\label{eq:prescribed-distortion}
 e^{-\varepsilon}G_\varepsilon(z)
 \le A(z)^*G_\varepsilon(z+\alpha)A(z)
 \le e^\varepsilon G_\varepsilon(z),\qquad
 \det G_\varepsilon(z)=1,
\end{equation}
In addition, $
 \|G_\varepsilon|_{\mathbb T}-G\|_{L^1(\mathbb T)}
 \le\varepsilon .$
\end{proposition}

Let us comment on this result. From the point of view of
dynamical rigidity, an $L^1$ invariant metric can be approximated
in $L^1$ by almost invariant metrics on a fixed complex strip.
This is closely related to renormalization: the starting point
in the theory of Avila and Krikorian \cite{ak,ak-monotonic}
is an $L^2$ conjugacy to rotations, i.e., there exists
$F\in L^2(\mathbb T,\mathrm{SL}(2,\mathbb R))$ such that
\begin{equation}\label{l2}
 F(x+\alpha)A(x)F(x)^{-1}\in\mathrm{SO}(2)
 \qquad\text{for a.e. }x\in\mathbb T.
\end{equation}
For Schr\"odinger cocycles, \eqref{l2} is guaranteed by Kotani
theory for almost every energy with zero Lyapunov exponent
\cite{kotani}. Note that \eqref{l2} is equivalent to the
existence of an $L^1$ invariant metric of determinant one:
take $G=F^\top F$ in one direction and $F=G^{1/2}$ in the other.
Thus Proposition~\ref{prop:prescribed-metric} implies

\begin{corollary}\label{cor:real-metric}
Let $\alpha$ be irrational and let
$A\in C^\omega(\mathbb T,\mathrm{SL}(2,\mathbb R))$ have degree
zero. If $(\alpha,A)$ is $L^2$-conjugate to rotations, then it is
analytically almost reducible.
\end{corollary}

We should point out that Corollary~\ref{cor:real-metric} is not
new. Indeed, in the renormalization theory of Avila and Krikorian
\cite{ak,ak-monotonic}, under $L^2$ conjugacy one has the identity
\[
 L(\alpha_n,A^{(n)}(\cdot+iy))
 =\beta_{n-1}^{-1}
 L(\alpha,A(\cdot+i\beta_{n-1}y)).
\]
The renormalization limits, together with quantization of
acceleration \cite{avila-global}, imply $\omega(\alpha,A)=0$.
Since $L(\alpha,A)=0$, the cocycle is subcritical, hence almost
reducible \cite{avila,avila-kam}. Our proof does not make use of
renormalization.
There is also a simple metric interpretation: at almost every
$x_*\in\mathbb T$,
\[
 G(x_*+\beta_{n-1}t)\longrightarrow G(x_*)
 \qquad\text{in }L^1_{\mathrm{loc}}(\mathbb R),
\]
where $\beta_{n-1}=|q_{n-1}\alpha-p_{n-1}|$.
In view of the a priori estimates of Avila and Krikorian,
this explains why the renormalization limits preserve constant
inner products \cite{ak}.

By Proposition~\ref{prop:prescribed-metric}, the same invariant
metric which appears in the renormalization procedure is an
$L^1$ limit on $\T$ of almost invariant metrics defined on a
fixed complex strip. In fact, by Theorem~\ref{thm:metric}, for
almost reducibility it suffices to construct the latter metrics;
no uniform bound on their $L^1$ norms on the real axis is needed.

A more direct rigidity result can be obtained if one has an
integrable invariant metric on just one nonreal line.
We write $H^2(\T_h)$ for the space of holomorphic matrix functions
$F$ on $\T_h$ such that
\[
 \sup_{|y|<h}\int_\T\|F(x+iy)\|^2\,dx<\infty.
\]

\begin{proposition}\label{prop:one-line-rigidity}
Let $\alpha\in\R\setminus\Q$ and let $A\colon\T\to\Sp(d,\R)$
extend holomorphically to a neighborhood of $\overline{\T_h}$,
where $h>0$. Put $A_h(x)=A(x+ih)$ and $K=\Sp(d,\R)\cap\U(d)$.
The following are equivalent.
\begin{enumerate}[label=\textup{(\roman*)}]
\item There is a positive definite Hermitian matrix field
$H\in L^1(\T)$ such that
\[
 A_h(x)^*H(x+\alpha)A_h(x)=H(x)\qquad\text{for a.e. }x\in\T.
\]
\item There exist $R\in K$ and $F\in H^2(\T_h)$, real symplectic
on $\T$, such that
\begin{equation}\label{eq:one-line-reduction}
 F(z+\alpha)A(z)F(z)^{-1}=R\qquad(z\in\T_h).
\end{equation}
\end{enumerate}
Under these conditions, every measurable real symplectic conjugacy
on $\T$ to a constant in $K$ extends, up to a null set, to a
function in $H^2(\T_h)$. If $G>0$ is any measurable real symmetric
matrix field on $\T$ satisfying
\[
 G^\top JG=J,\qquad A^\top G(\cdot+\alpha)A=G\qquad\text{a.e.},
\]
then $F$ in \eqref{eq:one-line-reduction} can be chosen so that
$F^\top F=G$ a.e.\ on $\T$, with the same $R$.
\end{proposition}

Note that integrability is assumed only for the boundary metric
$H$. In dimension two this implies that any measurable invariant
metric on $\T$ of determinant one has an analytic representative.
For the regularity of the conjugacy, it is important to reduce
to a constant: multiplying $F$ on the left by any measurable
rotation preserves \eqref{l2}. On the other hand, if $F_1$ and
$F_2$ satisfy \eqref{eq:one-line-reduction} with possibly different
constant rotations, then $F_2F_1^{-1}$ is a trigonometric polynomial
(Section~\ref{sec:one-line-proof}).

\subsection{Ideas of proof: from the continuous to the analytic setting}

% Historical paragraph moved from Section 1.1.

Let us recall a few results on invariant and adapted metrics
which motivate our approach. Sz.-Nagy \cite{sz-nagy} constructed
an invariant inner product for an operator with uniformly bounded
positive and negative powers. Adapted norms in hyperbolic dynamics
\cite{mather} and Lyapunov metrics in Pesin theory
\cite{pesin76,pesin77} are based on related ideas. When the Lyapunov
exponents vanish, one looks for almost invariant metrics.
This point of view was developed for continuous cocycles in
\cite{cnp,bn,bn-geometry}.

We owe much of the inspiration for this work to the beautiful
paper of Bochi and Navas \cite{bn}. The simple yet powerful idea
that lies at the heart of their approach, and of ours, is to
\textit{first look for an almost invariant metric and then seek
a conjugacy}. For a continuous linear cocycle with uniform
subexponential growth in both time directions, Bochi and Navas  \cite{bn}
construct such a metric using a Lyapunov metric. The inverse
of its positive square root then provides a continuous conjugacy
bringing the cocycle arbitrarily close to an isometry-valued
cocycle.

To pass from the continuous to the analytic category, there are
three issues: we need a holomorphic conjugacy within $\mathbb G$;
the cocycle must be brought close to a constant, rather than
merely to a unitary-valued map; and the conjugacy must be periodic
(on the appropriate cover).

\smallskip
\noindent\textit{The geometric mean and the structure group.}
To make the metric exactly invariant, Bochi and Navas perturb
the cocycle by solving the positive matrix equation
\[
P^*QP=R,\qquad P>0,
\]
where $Q$ and $R$ are two nearby metrics. Their solution
\cite[(1.7)--(1.8)]{bn} is precisely the geometric mean
$P=Q^{-1}\#R$ \cite{bhatia}.
Here we use the same geometric mean for a somewhat different
purpose. We keep the cocycle fixed and adjust the metric to
respect the structure group. The key observation is that the
defining symmetries of the group can be expressed as fixed-point
conditions on metrics. If $\theta$ is one of the corresponding
involutions, then $G\#\theta(G)$ is fixed by $\theta$, while
almost invariance is preserved by the covariance and monotonicity
of the geometric mean. Applying this construction successively
to the compatible involutions imposes all the required symmetries
(Lemmas~\ref{lem:metric-symmetries} and~\ref{lem:metric-means}).
This is why we are free to start with an arbitrary almost
invariant metric. The same idea allows us to descend the metric
from a double cover in the converse direction.

\smallskip
\noindent\textit{Analytic frames by spectral factorization.}
The square root of a Hermitian metric is not holomorphic in
general. We instead factor the boundary values of the metric.
Analytic matrix factorization goes back to Birkhoff \cite{birkhoff};
we use the theorem of Wiener and Masani \cite{wm1,wm2,br}.
By uniqueness of the normalized factor on the lifted strip, the
symmetries of the metric are inherited by the holomorphic factor.
Translation by one acts on it by a constant unitary multiplier
(Lemma~\ref{lem:factor}).

\smallskip
\noindent\textit{From almost isometries to constants.}
A holomorphic unitary-valued matrix function on a connected
complex domain is constant. A quantitative version of this fact
gives a unitary constant which approximates the transformed
cocycle on a smaller strip.
It remains to restore periodicity. The multiplier of the
holomorphic frame almost commutes with the approximating constant;
we use this to correct the frame within the compact group,
passing to a double cover if necessary
(Lemma~\ref{lem:periodic}).

\section{Preparing Lemmas}

\subsection{The geometric mean}\label{sec:geometric-mean}
An important feature of Theorem~\ref{thm:metric} is that the conjugacy and invariant metric preserve the structure group. For this purpose, the first important step is to construct an almost invariant metric with
the symmetries that characterize the structure group. These symmetries
can be expressed as fixed-point identities, and solved by geometric mean. 

The symplectic condition $M^TJM=J$, for example, can be written as
$M=J^{-1}M^{-T}J$. To impose symmetries of this kind on a metric, we
seek a symmetric mean of positive definite forms that respects
congruence and inversion. For positive scalars $p,q$, the geometric
mean $x$ satisfies $x/p=q/x$. For positive definite Hermitian
matrices $P,Q$, the corresponding identity is $P^{-1}X=X^{-1}Q$.
Both sides transform by the same similarity under a change of basis.
Equivalently, $XP^{-1}X=Q$. Bochi and Navas \cite{bn} used this congruence
equation to perturb a cocycle to an isometry for a given
metric~\cite[\S1.3, (1.7)--(1.8)]{bn}. Here we use its symmetry
in the two inputs. Since $XP^{-1}X=Q$ is equivalent to
$XQ^{-1}X=P$, any symmetry of this relation on positive definite
forms that interchanges $P$ and $Q$ fixes its unique positive solution.

For positive definite Hermitian matrices $P$ and $Q$, their geometric
mean \cite[Section~4.1]{bhatia} is
\begin{equation}\label{eq:mean}
 P\#Q=P^{1/2}(P^{-1/2}QP^{-1/2})^{1/2}P^{1/2}.
\end{equation}
It is the unique positive definite solution $X$ of $XP^{-1}X=Q$.
For every invertible $S$ and every $a,b>0$, we have
\begin{equation}\label{eq:mean-id}
 \begin{aligned}
 P\#Q&=Q\#P, &
 (aP)\#(bQ)&=(ab)^{1/2}(P\#Q),\\
 (S^*PS)\#(S^*QS)&=S^*(P\#Q)S, &
 P^{-1}\#Q^{-1}&=(P\#Q)^{-1},\\
 \overline P\#\overline Q&=\overline{P\#Q}, &
 P^T\#Q^T&=(P\#Q)^T.
 \end{aligned}
\end{equation}
The identities involving complex conjugation and transpose also
follow directly from the unique positive definite solution
characterization.

We will use the following monotonicity property
\cite[Section~4.1]{bhatia}.
\begin{lemma}\label{lem:mean-monotonicity}
Let $P_1,P_2,Q_1,Q_2$ be positive definite Hermitian matrices.
If $P_1\leqslant P_2$ and $Q_1\leqslant Q_2$, then
$P_1\#Q_1\leqslant P_2\#Q_2$.
\end{lemma}

We now use the geometric mean to impose the symmetries defining the
structure group. For $L=I_d$ or $L=J$, put
\begin{equation*}
 \mathcal R(F)(z)=\overline{F(\bar z)},\qquad
 \mathcal S_L(F)(z)=L^{-1}F(z)^{-T}L,\qquad
 \mathcal H_L(F)(z)=L^{-1}(F(\bar z)^*)^{-1}L.
\end{equation*}
Write $\Theta_{\mathbb G}$ for the set of involutions in the column
of $\mathbb G$ below. We set $\Theta_{\GL(d,\C)}=\varnothing$.
For $\SL(d,\F)$ and $\SO(d)$ we use the involutions of
$\GL(d,\F)$ and $\mathrm O(d)$, respectively, and impose the
determinant condition separately.
\begin{table}[htbp]
\centering
\small
\setlength{\tabcolsep}{4pt}
\begin{tabular}{@{}c|cccccc@{}}
$\mathbb G$
& $\operatorname{Sp}(d,\mathbb C)$ & $\operatorname{HSp}(d)$
& $\operatorname{U}(d)$ & $\operatorname{GL}(d,\mathbb R)$
& $\operatorname{Sp}(d,\mathbb R)$ & $\operatorname{O}(d)$\\
\hline
$\Theta_{\mathbb G}$
& $\{\mathcal S_J\}$ & $\{\mathcal H_J\}$
& $\{\mathcal H_{I_d}\}$ & $\{\mathcal R\}$
& $\{\mathcal R,\mathcal S_J\}$ & $\{\mathcal R,\mathcal S_{I_d}\}$
\end{tabular}
\caption{Involutions defining the structure groups.}
\label{tab:group-involutions}
\end{table}

For the groups in Table~\ref{tab:group-involutions} and real $x$,
one has $G(x)\in\mathbb G$ if and only if
$\theta(G)(x)=G(x)$ for every $\theta\in\Theta_{\mathbb G}$.
This gives the following lemma.

\begin{lemma}\label{lem:metric-symmetries}
Let $\mathbb G$ be one of the groups in Table~\ref{tab:group-involutions}
and let $G\in C_r(\mathbb T,\operatorname{GL}(d,\mathbb C))$ be positive
definite Hermitian. If $\theta(G)=G$ on $\overline{\mathbb T_r}$ for
every $\theta\in\Theta_{\mathbb G}$, then $G(x)\in\mathbb G$ for every real $x$.
\end{lemma}

Using these fixed-point identities, we construct a map from positive
definite Hermitian metrics to metrics with the prescribed group structure.

\noindent\textbf{Notation.}
For $\mathbb G$ in \eqref{eq:groups} or Table~\ref{tab:group-involutions},
write $\Pi_{\mathbb G}:\{G\in C_r(\mathbb T,\operatorname{GL}(d,\mathbb C)):
G>0\}\longrightarrow C_r(\mathbb T,\mathbb G)$ for the map given as
follows. For each involution $\theta$, set $\Phi_\theta(G)=G\#\theta(G)$.
For $\mathbb G$ in Table~\ref{tab:group-involutions}, if
$\Theta_{\mathbb G}=\{\theta\}$, put $\Pi_{\mathbb G}(G)=\Phi_\theta(G)$.
If $\Theta_{\mathbb G}=\{\theta_1,\theta_2\}$, with the involutions in
the order listed in Table~\ref{tab:group-involutions}, put
$\Pi_{\mathbb G}(G)=\Phi_{\theta_2}(\Phi_{\theta_1}(G))$.
For $\mathbb G=\operatorname{GL}(d,\mathbb C)$, put $\Pi_{\mathbb G}(G)=G$.
For each remaining group, write
$\mathbb G=\mathbb G'\cap\operatorname{SL}(d,\mathbb C)$, where
$\mathbb G'$ is the corresponding group without the determinant-one
condition, and put
$\Pi_{\mathbb G}(G)=(\det\Pi_{\mathbb G'}(G))^{-1/d}\Pi_{\mathbb G'}(G)$.

\begin{lemma}\label{lem:metric-means}
Let $\mathbb G$ be one of the groups in \eqref{eq:groups}, and let
$G\in C_h(\mathbb T,\operatorname{GL}(d,\mathbb C))$ be positive
definite Hermitian. Then $\Pi_{\mathbb G}(G)\in C_h(\mathbb T,\mathbb G)$.
Moreover, $P=\Pi_{\mathbb G}(G)$ satisfies $\theta(P)=P$ on the
whole closed strip for every $\theta\in\Theta_{\mathbb G}$, with
$\det P=1$ there for $\SL(d,\F)$ and $\SO(d)$.
\end{lemma}

\begin{proof}
First consider the groups in Table~\ref{tab:group-involutions}.
By \eqref{eq:mean-id}, each $\theta$ preserves the geometric mean.
Since $\theta^2=\operatorname{id}$ gives $\theta(\Phi_\theta(G))=\theta(G)\#G=\Phi_\theta(G)$, by Lemma \ref{lem:metric-symmetries} the conclusion holds for $\# \Theta_{\mathbb G}=1$. 
For the case $\# \Theta_{\mathbb G}=2$, we have $\Pi_{\mathbb G}(G)=\Phi_{\theta_2}(\Phi_{\theta_1}(G))$, and put $Q=\Phi_{\theta_1}(G)$. As above, we have $\theta_1(Q)=Q$ and $\theta_2(\Phi_{\theta_2}(Q))=\Phi_{\theta_2}(Q)$.
Moreover, since $\theta_1\theta_2=\theta_2\theta_1$, we have $\theta_1(\Phi_{\theta_2}(Q))=\Phi_{\theta_2}(\theta_1(Q))=\Phi_{\theta_2}(Q)$.
Thus $\theta_j(\Pi_{\mathbb G}(G))=\Pi_{\mathbb G}(G)$ for $j=1,2$.
Lemma~\ref{lem:metric-symmetries} gives the conclusion.
The complex general linear case is immediate. For $\SL(d,\F)$,
determinant normalization preserves the reality symmetry when
$\F=\R$. For $\SO(d)$ the metric $P_0=\Pi_{\mathrm O(d)}(G)$ already has
determinant one throughout the strip, since $P_0^TP_0=I$ and
$\det P_0>0$.
\end{proof}

\subsection{Spectral factorization on a strip}\label{sec:factorization}

The proof of Theorem~\ref{thm:metric} requires constructing a holomorphic conjugacy from an almost invariant Hermitian metric. To obtain the requisite frame, we apply the spectral factorization theorem of Wiener and Masani \cite{wm1,wm2} to the metric's boundary values.

\begin{theorem}[Wiener--Masani]\label{thm:disk-spectral}
Let $G$ be a nonnegative Hermitian matrix function on
$\partial\mathbb D$ with integrable entries and
$\log\det G\in L^1(\partial\mathbb D)$. There exists a matrix
function $F$ with entries in $H^2(\mathbb D)$ such that
$G=F^*F$ almost everywhere on $\partial\mathbb D$,
$F(0)>0$, and
\begin{equation*}
 (\det F(0))^2
 =\exp\left(\frac{1}{2\pi}\int_0^{2\pi}
              \log\det G(e^{it})\,\mathrm dt\right).
\end{equation*}
If $aI_d\leqslant G\leqslant bI_d$ almost everywhere for some
$0<a\leqslant b<\infty$, then $F$ and $F^{-1}$ are bounded and
holomorphic on $\mathbb D$. Among such factors the condition
$F(0)>0$ determines $F$ uniquely.
\end{theorem}

 Note that Wiener and
Masani use the convention $G=FF^*$, while applying their theorem to
$G^T$ and transposing the factor gives the convention $G=F^*F$
used above. This bounded form is also given in
\cite[Proposition~6.1]{br}.

\begin{lemma}
\label{cor:factor-group}\label{lem:factor}
Let $G$ be a continuous positive definite Hermitian metric
on $\overline{\T_h}$ with $\theta(G)=G$ for every
$\theta\in\Theta_{\mathbb G}$. For $\SL(d,\F)$ and $\SO(d)$ assume
also that $\det G=1$. Suppose that
$aI_d\leqslant G\leqslant bI_d$ on $\partial\mathbb T_h$, where
$0<a\leqslant b<\infty$. There exists a unique holomorphic factor
$F$ on $\widetilde{\T}_h$ with $F(x)\in\mathbb G$ for $x\in\R$,
normalized by $F(0)>0$, and a constant $V\in\mathbb G\cap\operatorname{U}(d)$
such that
\begin{equation}\label{eq:mult}
 F(z+1)=VF(z).
\end{equation}
Moreover,
$F$ and $F^{-1}$ are bounded as $\|F\|_h\leqslant b^{1/2}$, $\|F^{-1}\|_h\leqslant a^{-1/2}$ and
\begin{equation}\label{eq:factor}
 G(z)=F(z)^*F(z)
\end{equation}
almost everywhere on both boundary lines $\partial \T_h$, in the sense of nontangential
boundary values. 
\end{lemma}

\begin{proof}
Choose a conformal bijection
$\psi:\widetilde{\mathbb T}_h\to\mathbb D$ with $\psi(0)=0$,
and put $\widetilde G=G\circ\psi^{-1}$.
By Theorem~\ref{thm:disk-spectral}, there is a bounded holomorphic
factor $\widetilde F$, with bounded inverse and $\widetilde F(0)>0$,
such that $\widetilde G=\widetilde F^*\widetilde F$ almost everywhere
on $\partial\mathbb D$.
Set $\tau(\zeta)=\psi(\psi^{-1}(\zeta)+1)$.
Since $G(z+1)=G(z)$, we have $\widetilde G(\tau(\zeta))
=\widetilde G(\zeta)$, which gives
$\widetilde F(\tau(\zeta))^*\widetilde F(\tau(\zeta))
=\widetilde F(\zeta)^*\widetilde F(\zeta)$
almost everywhere on $\partial\mathbb D$.
{
Any two bounded holomorphic factors $F_1,F_2$ with bounded inverses
and the same boundary Gram matrix differ by a constant unitary left
factor. Indeed, $R=F_2F_1^{-1}$ is unitary almost everywhere on the
boundary. The $H^\infty$ maximum principle applied to $R$ and $R^{-1}$
gives $\|R\|,\|R^{-1}\|\leqslant1$ in the disk. Hence $R$ is
unitary throughout, and thus constant since the squared norm of
each holomorphic column is constant. The same argument applies on
the lifted strip by conformal transport. In particular,}
$\widetilde F(\tau(\zeta))=V\widetilde F(\zeta)$
for a constant $V\in\operatorname{U}(d)$.
Define $F=\widetilde F\circ\psi$.
Then $G(z)=F(z)^*F(z)$ almost everywhere on both boundary lines,
$F(0)>0$, and $\widetilde F(\tau(\zeta))=V\widetilde F(\zeta)$ gives $F(z+1)=VF(z)$.
The boundary bounds and the maximum principle give
$\|F\|_h\leqslant b^{1/2}$ and
$\|F^{-1}\|_h\leqslant a^{-1/2}$.

For every $\theta\in\Theta_{\mathbb G}$, the operation $\theta$
is multiplicative, commutes with adjoints, and preserves bounded
holomorphic invertibility.
By the assumed symmetries, $\theta(G)=G$.
Thus $\theta(F)^*\theta(F)=\theta(F^*F)=\theta(G)=G$
almost everywhere on both boundary lines.
The same uniqueness argument gives
$\theta(F)=U_\theta F$ for a constant
$U_\theta\in\operatorname{U}(d)$.
Since $F(0)>0$ and $\theta$ preserves positive definiteness,
$\theta(F)(0)>0$.
The identity $\theta(F)(0)=U_\theta F(0)$ and uniqueness of
polar decomposition then give $U_\theta=I_d$, hence $\theta(F)=F$, so $F$ has all the prescribed symmetries.
For $\SL(d,\F)$ and $\SO(d)$, the identity $\det G=1$ on the
boundary gives $|\det F|=1$ there almost everywhere. The maximum principle applied to $\det F$ and
$(\det F)^{-1}$ gives $|\det F|=1$ throughout the strip.
Hence $\det F$ is constant, and $F(0)>0$ gives $\det F=1$.
It follows that $\det V=1$.
In all cases, $F(x)\in\mathbb G$ for real $x$, and
$V=F(1)F(0)^{-1}\in\mathbb G\cap\operatorname{U}(d)$.
\end{proof}

\subsection{Periodic analytic conjugacies}\label{sec:periodic}
To remove the multiplier $V$ in Lemma~\ref{lem:factor}, we
will need a periodic correction that commutes with a given positive
Hermitian matrix $H$. For Theorem~\ref{thm:metric} we take $H=I_d$.

\begin{lemma}\label{lem:periodic}
Let $\alpha\in\R$, let $\mathbb G$ be one of the groups in
\eqref{eq:groups}, and put
$\mathcal K=\mathbb G\cap\operatorname{U}(d)$, with Lie algebra
$\mathfrak k$.
Let $H\in\mathbb G$ be positive definite Hermitian. Take
$p=\chi(\mathbb G)$ if $H=I_d$. Otherwise take $p=2$ for
$\GL(d,\R)$, $\SL(d,\R)$ and $\Sp(d,\R)$, and $p=1$ for the
remaining groups.
There exist $C=C(\mathbb G,d)>0$ and
$\gamma_*=\gamma_*(\mathbb G,d)>0$ such that, if
$V,U\in\mathcal K$ commute with $H$ and satisfy $\|[V,U]\|\leqslant\gamma<\gamma_*$,
then there exist $\tilde V,\tilde U\in\mathcal K$ and
$X,Y\in\mathfrak k$ all commuting with $H$ and satisfying
\begin{equation*}
 V=e^Y\tilde V,\qquad
 [Y,\tilde V]=[\tilde V,\tilde U]=0,\qquad
 \|Y\|\leqslant1,
\end{equation*}
\begin{equation*}
 \|[Y,U]\|+\|\tilde U-e^{-\alpha Y}U\|
 \leqslant C\gamma,
\end{equation*}
and
\begin{equation}\label{eq:period-x}
 e^{pX}=\tilde V^p,\qquad
 [X,\tilde U]=0,\qquad
 \|X\|\leqslant(d+1)\pi.
\end{equation}
\end{lemma}

\begin{proof}
{
For $\gamma=0$, take $\tilde V=V$, $\tilde U=U$ and $Y=0$, and
proceed to the choice of $X$ below. For $\gamma>0$ we keep the
cluster separation $\delta$ free, with $\delta$ and $\gamma/\delta$
sufficiently small in terms of $d$. We will specify $\delta$ at
the end of the proof.\par}

Write the spectrum of $V$ as a disjoint union
$\Lambda=\Lambda_1\cup\cdots\cup\Lambda_r$, where $\Lambda_j$ are obtained by joining eigenvalues at distance
at most $\delta$ and taking the connected components.
Each $\Lambda_j$ has diameter at most $(d-1)\delta$, while $\Lambda_j$ and $\Lambda_k$ are separated by more than $\delta$ when $j \neq k$.
When $\mathbb G\subset\GL(d,\R)$ or
$\mathbb G=\Sp(d,\C)$, the spectrum of $V$ is invariant under
complex conjugation. Write $\bar j$ for the index such that
$\Lambda_{\bar j}=\{\bar\lambda:\lambda\in\Lambda_j\}$.
$\Lambda_j$ is called self-conjugate if $\bar j=j$. For each $\lambda\in\Lambda$, let $P_\lambda$ be the orthogonal
projection onto the corresponding eigenspace of $V$, and put
$P_j=\sum_{\lambda\in\Lambda_j}P_\lambda$.

We set $\tilde V=\sum_{j=1}^r\lambda_jP_j$.
{
For $\GL(d,\C)$, $\SL(d,\C)$, $\U(d)$ and $\HSp(d)$, choose
$\lambda_j\in\Lambda_j$. For the real groups and $\Sp(d,\C)$, choose
representatives $\lambda_j\in\Lambda_j$ in conjugate pairs on
distinct conjugate clusters. For a self-conjugate cluster
choose $\lambda\in\Lambda_j$ and take the sign $\lambda_j=\pm1$
nearest to $\lambda$. Then
$|\lambda-\lambda_j|\leqslant|\lambda-\bar\lambda|\leqslant(d-1)\delta$.
Thus $\|\tilde V-V\|\leqslant C_d\delta$ in every case.\par}
For $\mathbb G=\SL(d,\C)$, multiply $\tilde V$ by a unit scalar
$c_V$ such that $c_V^d\det\tilde V=1$.
The determinant estimate
$|\det M-\det N|\leqslant d\|M-N\|$ for unitary $M,N$
allows us to choose $|c_V-1|\leqslant C_d\delta$.
Continue to denote the matrix by $\tilde V$.
{
Absorb the common scalar, if present, in the representatives
$\lambda_j$. Then $[V,\tilde V]=0$ and
$\|\tilde V-V\|\leqslant C_d\delta$. Its principal logarithmic
correction
\[
 Y=\log(V\tilde V^{-1})=\sum_{\lambda\in\Lambda}y_\lambda P_\lambda
\]
is skew-Hermitian, commutes with $V$ and $\tilde V$, and satisfies
$\|Y\|\leqslant C_d\delta\leqslant1$. For $\lambda\in\Lambda_j$ and
$\lambda'\in\Lambda_{j'}$ we have
$\tilde V|_{\operatorname{Ran}P_j}=\lambda_j I$ and
$\tilde V|_{\operatorname{Ran}P_{j'}}=\lambda_{j'} I$.}
Then $y_\lambda=\log(\lambda/\lambda_j)$ and
$y_{\lambda'}=\log(\lambda'/\lambda_{j'})$.
Since $\|Y\|\leqslant C_d\delta$, both quotients lie in
$\{|\zeta-1|<1/2\}$ for sufficiently small $\delta$.
If $j=j'$, the bound $|(\log)'(\zeta)|\leqslant2$ on this disk gives
$|y_\lambda-y_{\lambda'}|\leqslant2|\lambda-\lambda'|$.
If $j\ne j'$, then $|\lambda-\lambda'|>\delta$ and
$|y_\lambda-y_{\lambda'}|\leqslant2\|Y\|
\leqslant C_d\delta\leqslant C_d|\lambda-\lambda'|$.
Thus $|y_\lambda-y_{\lambda'}|\leqslant C_d|\lambda-\lambda'|$
for all $\lambda,\lambda'\in\Lambda$.

Since
$P_\lambda[V,U]P_\mu=(\lambda-\mu)P_\lambda UP_\mu$,
orthogonality in the Frobenius inner product gives
\begin{equation*}
 \|[Y,U]\|^2
 \leqslant\|[Y,U]\|_{\mathrm F}^2
 =\sum_{\lambda,\mu\in\Lambda}
 |y_\lambda-y_\mu|^2\|P_\lambda UP_\mu\|_{\mathrm F}^2 \leqslant C_d\|[V,U]\|_{\mathrm F}^2
 \leqslant C_d\gamma^2.
\end{equation*}

Put $U_1=e^{-\alpha Y}U$ and
$U_{\mathrm b}=\sum_{j=1}^rP_jU_1P_j$.
Since $[V,Y]=0$ and $\alpha\in\R$,
we have
$ [V,U_1]=e^{-\alpha Y}[V,U],\
 \|[V,U_1]\|\leqslant\gamma.$
The separation of distinct clusters gives
\begin{equation*}
 \|U_1-U_{\mathrm b}\|_{\mathrm F}^2
 =\sum_{j\ne k}
\sum_{\lambda\in\Lambda_j,\,\mu\in\Lambda_k}
 \|P_\lambda U_1P_\mu\|_{\mathrm F}^2\leqslant\delta^{-2}\|[V,U_1]\|_{\mathrm F}^2.
\end{equation*}
Thus
$\eta:=\|U_1-U_{\mathrm b}\|
\leqslant\sqrt d\,\delta^{-1}\gamma$.
We set
$\tilde U=U_{\mathrm b}(U_{\mathrm b}^*U_{\mathrm b})^{-1/2}$. Thus $\tilde U\in\U(d)$ by polar decomposition.
Since every singular value of $U_{\mathrm b}$ lies in
$[1-\eta,1+\eta]$, we obtain
$\|\tilde U-U_{\mathrm b}\|\leqslant\eta$ and thus
$\|\tilde U-U_1\|\leqslant2\eta$.
The identity
$[P_j,U_{\mathrm b}]=[P_j,U_{\mathrm b}^*]=0$
gives $[P_j,\tilde U]=0$, hence $[\tilde V,\tilde U]=0$. 

Next, we verify that $\tilde V,\tilde U\in\mathcal K$ and
$Y\in\mathfrak k$.
For $\mathbb G=\GL(d,\C)$ or $\U(d)$,
these follow from the above argument.

\begin{enumerate}
\item
For $\mathbb G=\SL(d,\C)$, the normalization above gives
$\det\tilde V=1$.
Thus $\operatorname{tr}Y\in2\pi i\Z$.
Choose $\delta$ sufficiently small that
$d\|Y\|<2\pi$.
Then $\operatorname{tr}Y=0$, so $Y\in\mathfrak k$ and
$\det U_1=e^{-\alpha\operatorname{tr}Y}\det U=1$.
Multiply $\tilde U$ by a unit scalar $c_U$ satisfying
$c_U^d\det\tilde U=1$.
Since $\|\tilde U-U_1\|\leqslant C_d\gamma/\delta$ and $\det U_1=1$,
we may choose $|c_U-1|\leqslant C_d\gamma/\delta$.
This preserves $[\tilde V,\tilde U]=0$ and the error bound.
Continue to denote the resulting matrix by $\tilde U$.

\item
For $\mathbb G\subset\GL(d,\R)$,
$\overline{P_j}=P_{\bar j}$ and
$\lambda_{\bar j}=\overline{\lambda_j}$ give
$\overline{\tilde V}=\tilde V$.
The power series for the logarithm gives $\overline Y=Y$.
Hence $\overline{U_1}=U_1$ and
$\overline{U_{\mathrm b}}=U_{\mathrm b}$.
The formula for the polar factor gives
$\overline{\tilde U}=\tilde U$.
Thus $\tilde V,\tilde U\in\mathrm O(d)$ and $Y^T=-Y$.

\item
For $\mathbb G\subset\SL(d,\R)$,
$\|\tilde V-V\|<2$ gives $\det\tilde V=\det V=1$.
Since $Y$ is real and $Y^T=-Y$, we have
$\operatorname{tr}Y=0$ and $\det U_1=\det U=1$.
Taking $\gamma$ sufficiently small that $\|\tilde U-U_1\|<2$
gives $\det\tilde U=1$.
Thus $\tilde V,\tilde U\in\mathrm{SO}(d)$.

\item
For $\mathbb G=\Sp(d,\C)$, a unitary matrix $M$ belongs to
$\mathcal K$ if and only if $MJ=J\overline M$.
The identities
$J\overline{P_j}J^{-1}=P_{\bar j}$ and
$\lambda_{\bar j}=\overline{\lambda_j}$ give
$J\overline{\tilde V}J^{-1}=\tilde V$.
The power series for the logarithm then gives
$J\overline YJ^{-1}=Y$, and hence
$J\overline{U_1}J^{-1}=U_1$.
Therefore
$J\overline{U_{\mathrm b}}J^{-1}=U_{\mathrm b}$.
The formula for the polar factor gives
$J\overline{\tilde U}J^{-1}=\tilde U$.
Thus $\tilde V,\tilde U\in\mathcal K$ and $Y\in\mathfrak k$.

\item
For $\mathbb G=\HSp(d)$, a unitary matrix $M$ belongs to
$\mathcal K$ if and only if $MJ=JM$.
Since $VJ=JV$, we have $P_jJ=JP_j$ and
$\tilde VJ=J\tilde V$.
It follows that $YJ=JY$, $U_1J=JU_1$ and
$U_{\mathrm b}J=JU_{\mathrm b}$.
The formula for the polar factor gives $\tilde UJ=J\tilde U$.
Thus $\tilde V,\tilde U\in\mathcal K$ and $Y\in\mathfrak k$.

\item
For $\mathbb G=\Sp(d,\R)$, the preceding reality and
symplectic identities give
$\tilde V,\tilde U\in
\Sp(d,\C)\cap\GL(d,\R)\cap\U(d)=\mathcal K$
and $Y\in\mathfrak k$.
\end{enumerate}

Since $H$ commutes with $V$, it commutes with each spectral
projection $P_\lambda$ and hence with $\tilde V$ and $Y$. It also
commutes with $U$, so the block compression, polar decomposition
and scalar correction above preserve commutation with $H$.
This proves $[\tilde U,H]=0$, including the case $\gamma=0$.

{
It remains to choose $X\in\mathfrak k$ satisfying
\eqref{eq:period-x}. We construct it using joint eigenspaces of the
commuting normal matrices $\tilde V,\tilde U,H$.

For $\GL(d,\C)$ and $\U(d)$, use a skew-Hermitian logarithm of
$\tilde V$ with angles in $(-\pi,\pi]$, constant on its eigenspaces.
This also works for $\HSp(d)$ since $\tilde V$ commutes with $J$.
For $\SL(d,\C)$ take a common orthonormal eigenbasis of all three matrices. If the angles
sum to $2\pi m$, subtract $2\pi m$ from one angle. The logarithm
is now traceless, still commutes with $\tilde U$ and $H$, and has norm at
most $(d+1)\pi$.

In the real cases with $p=2$, put $X=0$ on the $\pm1$ eigenspaces
of $\tilde V$ and use the principal logarithm on the other
eigenspaces. Conjugate eigenvalues receive opposite angles, so
$X$ is real skew-symmetric, commutes with $\tilde U$ and $H$
and satisfies $e^{2X}=\tilde V^2$. For $\Sp(d,\R)$ this $X$
also commutes with $J$, since $\tilde V$ does.

In the remaining real cases $p=1$ and $H=I_d$.
For $\SL(2,\R)$ and $\SO(2)$ use a rotation
logarithm of angle at most $\pi$ in absolute value. For $\Sp(d,\R)$,
both matrices commute with $J$. Choose a skew-Hermitian logarithm of
$\tilde V$ on the $i$-eigenspace of $J$ as in the unitary case,
and its complex conjugate on the $-i$-eigenspace. The resulting
$X$ is real skew-symmetric and commutes with $J$ and $\tilde U$.

For $\Sp(d,\C)$, the antiunitary $\mathcal Jv=J\bar v$ commutes
with both unitaries and $\mathcal J^2=-I$.
Since $H^T JH=J$ and $H^*=H$, we have
$H\mathcal J=\mathcal JH^{-1}$. Thus $\mathcal J$ carries the joint
eigenspace for $(\lambda,\mu,\rho)$ to that for
$(\bar\lambda,\bar\mu,\rho^{-1})$. Choose orthonormal bases in pairs
$v,\mathcal Jv$, also on each self-conjugate joint eigenspace,
where this follows by induction since $v\perp\mathcal Jv$.
Assign $X$ the eigenvalues $i\theta,-i\theta$ on such a pair,
where $e^{i\theta}=\lambda$ and $|\theta|\leqslant\pi$.
Then $X$ is skew-Hermitian and commutes with $\mathcal J$ and
$\tilde U$ as well as $H$. In particular this handles $\lambda=-1$
without leaving the Lie algebra.\par}

{
Finally, $\|[Y,U]\|\leqslant C_d\gamma$ and
$\|\tilde U-e^{-\alpha Y}U\|\leqslant C_d\gamma/\delta$.
Choosing $\delta$ to be a sufficiently small constant depending
only on $d$ proves the lemma.}
\end{proof}

\section{Proof of Theorem~\ref{thm:metric}}

\textup{(1)}
Assume \eqref{eq:reverse} and set $D_B(z)=(D_B A)(z)$ and
$Q(z)=(B(z)^{-1})^*B(z)^{-1}$.
Since $U$ is unitary, \eqref{eq:reverse} gives, for
$\varepsilon<1/2$,
$e^{-4\varepsilon}I_d\leqslant D_B(z)^*D_B(z)
\leqslant e^{4\varepsilon}I_d$.
The identity
\begin{equation*}
 A(z)^*Q(z+\alpha)A(z)
 =(B(z)^{-1})^*D_B(z)^*D_B(z)B(z)^{-1}
\end{equation*}
therefore gives
\begin{equation}\label{Q invariant}
 e^{-4\varepsilon}Q(z)
 \leqslant A(z)^*Q(z+\alpha)A(z)
 \leqslant e^{4\varepsilon}Q(z).
\end{equation}
Furthermore,
$\|Q\|_h=\|B^{-1}\|_h^2$ and
$\|Q^{-1}\|_h=\|B\|_h^2$.

Put $G(z)=Q(z)\#Q(z+1)$.
Since $q\in\{1,2\}$, we have
$Q\in C_h(2\T,\GL(d,\C))$, and hence
$G(z+1)=Q(z+1)\#Q(z+2)=Q(z+1)\#Q(z)=G(z)$.
By \eqref{eq:mean-id} and monotonicity of the geometric mean,
the periodicity $A(z+1)=A(z)$ together with \eqref{Q invariant}
gives
$e^{-4\varepsilon}G(z)\leqslant
A(z)^*G(z+\alpha)A(z)\leqslant e^{4\varepsilon}G(z)$.
Since
$m_h(B)^{-2}I_d\leqslant Q\leqslant m_h(B)^2I_d$,
monotonicity of the geometric mean also gives
$m_h(B)^{-2}I_d\leqslant G\leqslant m_h(B)^2I_d$.

For each involution $\theta$ in the definition of $\Pi_{\mathbb G}$,
the fact $B \in C^\omega(q \T,\mathbb G)$ gives
$\theta(B)=B$.
Hence $\theta(Q)=Q$ and
$\theta(G)=\theta(Q)\#\theta(Q(\cdot+1))=G$.
In the cases $\mathbb G=\SL(d,\F)$ or $\mathbb G=\SO(d)$,
$\det B=1$ gives $\det Q=1$ and
$\det G=(\det Q\,\det Q(\cdot+1))^{1/2}=1$.
Thus $\Pi_{\mathbb G}(G)=G$, and Lemma~\ref{lem:metric-means}
gives $G\in C_h(\T,\mathbb G)$.
This proves part~\textup{(1)}, with
$m_h(G)\leqslant m_h(B)^2$.

\smallskip
\noindent
\textup{(2)}
{
We prove the forward implication in a form that will also be used
for Theorem~\ref{thm:normal}. Part~\textup{(2)} follows by taking
$R=I_d$.

\begin{proposition}\label{prop:relative}
Let $\alpha,A,h,h_0,G,\varepsilon$ be as in
Theorem~\ref{thm:metric}\textup{(2)}. Suppose that $R\in C_{h_0}^\omega(\T,\mathbb G)$ satisfies
\begin{equation}\label{eq:compatibility}
 G(z)R(z)=R(z)^*G(z)>0,\qquad
 A(z)R(z)=R(z+\alpha)A(z).
\end{equation}
Then there are $B\in C_h^\omega(p\T,\mathbb G)$, $U\in K$ and
a positive definite Hermitian constant $H\in\mathbb G$ such that
\eqref{eq:forward} holds and
\begin{equation}\label{eq:simul}
 B(z)^{-1}R(z)B(z)=H,\qquad [U,H]=0.
\end{equation}
Here $p$ is as in Lemma~\ref{lem:periodic}, with $H=I_d$ precisely
when $R\equiv I_d$. The constants in \eqref{eq:forward} are independent
of $R$.
\end{proposition}
}

\begin{proof}
Fix $h_1=(h+h_0)/2$ and set $P=\Pi_{\mathbb G}(G)$.
By Lemma~\ref{lem:metric-means}, $P\in C_{h_1}(\T,\mathbb G)$
and $P$ satisfies all symmetry and determinant hypotheses
of Lemma~\ref{lem:factor}.
We claim that, on $\overline{\T_{h_1}}$,
\begin{equation}\label{eq:proj-bound}
 m_{h_0}(G)^{-2\beta_{\mathbb G}}I_d\leqslant P(z)
 \leqslant m_{h_0}(G)^{2\beta_{\mathbb G}}I_d
\end{equation}
and
\begin{equation}\label{eq:proj-inv}
 e^{-2\varepsilon}P(z)
 \leqslant A(z)^*P(z+\alpha)A(z)
 \leqslant e^{2\varepsilon}P(z).
\end{equation}

Write $(\mathcal TG)(z)=A(z)^*G(z+\alpha)A(z)$.
For each involution $\theta$ in the definition of $\Pi_{\mathbb G}$,
the fact $A\in C_{h_0}^\omega(\T,\mathbb G)$ gives $\theta(A)=A$.
Hence
$\theta(\mathcal TG)
=\theta(A)^*\theta(G)(\cdot+\alpha)\theta(A)
=\mathcal T\theta(G)$.
For $\theta=\mathcal R,\mathcal S_L$ or $\mathcal H_L$, applying
$\theta$ to
$e^{-\varepsilon}G\leqslant\mathcal TG\leqslant e^\varepsilon G$
gives
$e^{-\varepsilon}\theta(G)\leqslant
\mathcal T\theta(G)\leqslant e^\varepsilon\theta(G)$,
where $\mathcal S_L$ and $\mathcal H_L$ reverse the order and
invert positive scalar factors.
By \eqref{eq:mean-id} and monotonicity of the geometric mean,
$e^{-\varepsilon}\Phi_\theta(G)
\leqslant(\mathcal TG)\#(\mathcal T\theta(G))
=\mathcal T\Phi_\theta(G)
\leqslant e^\varepsilon\Phi_\theta(G)$.
Similarly, applying $\theta$ to
$m_{h_0}(G)^{-1}I_d\leqslant G\leqslant m_{h_0}(G)I_d$
gives
$m_{h_0}(G)^{-1}I_d\leqslant\theta(G)
\leqslant m_{h_0}(G)I_d$ and
$m_{h_0}(G)^{-1}I_d\leqslant\Phi_\theta(G)
\leqslant m_{h_0}(G)I_d$.

For the cases $\mathbb G \neq \SL(d,\F)$, $P$ is either $G$,
$\Phi_\theta(G)$, or
$\Phi_{\theta_2}(\Phi_{\theta_1}(G))$, so
\eqref{eq:proj-bound} and \eqref{eq:proj-inv} follow.\footnote{
In the last case, apply the preceding estimates once more to
$\Phi_{\theta_1}(G)$.}
For $\mathbb G=\SL(d,\F)$, where $\F=\R$ or $\C$, set
$Q=\Pi_{\GL(d,\F)}(G)$.
Then $P=(\det Q)^{-1/d}Q$, and
$e^{-\varepsilon}Q\leqslant\mathcal TQ\leqslant e^\varepsilon Q$
and
$m_{h_0}(G)^{-1}I_d\leqslant Q\leqslant m_{h_0}(G)I_d$.
Since $\det A=1$,
$\mathcal TP=(\det Q(\cdot+\alpha))^{-1/d}\mathcal TQ$
and $\det(\mathcal TQ)=\det Q(\cdot+\alpha)$.
Taking determinants in the comparison for $Q$ gives
$e^{-\varepsilon}\leqslant
(\det(\mathcal TQ)/\det Q)^{1/d}\leqslant e^\varepsilon$.
Consequently,
$e^{-2\varepsilon}P\leqslant\mathcal TP
\leqslant e^{2\varepsilon}P$.
If $t_1,\ldots,t_d$ are the eigenvalues of $Q$, the corresponding
eigenvalues of $P$ are
\[
 \frac{t_i}{(\prod_jt_j)^{1/d}}
 =\prod_{j\ne i}(t_i/t_j)^{1/d}
 \in\bigl[m_{h_0}(G)^{-2(1-1/d)},m_{h_0}(G)^{2(1-1/d)}\bigr].
\]
This proves \eqref{eq:proj-bound} and \eqref{eq:proj-inv}
in all cases.

We also have $PR=R^*P>0$. Indeed, each defining involution fixes
$R$, is multiplicative and commutes with adjoints. Applying it to
$GR=R^*G$ therefore gives $\theta(G)R=R^*\theta(G)$.
Since $G^{1/2}RG^{-1/2}>0$, the eigenspaces of $R$ give a direct
sum, orthogonal for both forms. By congruence invariance the geometric mean
has the same property. This argument applies at every step of
$\Pi_{\mathbb G}$, and scalar normalization preserves the identity.

Choose $F$ as in Lemma~\ref{lem:factor} such that $P=F^*F$ almost everywhere on $\partial\T_{h_1}$.
By \eqref{eq:proj-bound},
\begin{equation}\label{eq:factor-bound}
 \max\{\|F\|_{h_1},\|F^{-1}\|_{h_1}\}
 \leqslant m_{h_0}(G)^{\beta_{\mathbb G}}.
\end{equation}

The bounded holomorphic function $FRF^{-1}$ has Hermitian boundary
values almost everywhere on both lines, by $PR=R^*P$ and
\eqref{eq:factor}. For each $v\in\C^d$ the imaginary part of
$v^*FRF^{-1}v$ is bounded and harmonic with zero boundary values
almost everywhere. It vanishes by the Poisson formula after
conformal transport to the disk. Hence $v^*FRF^{-1}v$ is constant,
and polarization gives
$ FRF^{-1}=H$
for a Hermitian constant $H$. Its eigenvalues are positive since
$GR>0$, and evaluation at zero gives $H\in\mathbb G$.
By \eqref{eq:mult} and periodicity of $R$ we have $[V,H]=0$.

Define $D(z)=F(z+\alpha)A(z)F(z)^{-1}$.
By \eqref{eq:compatibility}, $D(z)H=HD(z)$.
By \eqref{eq:proj-inv},
$e^{-2\varepsilon}I_d\leqslant D(z)^*D(z)
\leqslant e^{2\varepsilon}I_d$
for almost every $z\in\partial\T_{h_1}$.
The lower metric bound makes $A$ invertible on the closed
substrip. By compactness, $A^{-1}$ is bounded there. Thus $D$ and
$D^{-1}$ belong to $H^\infty$ on the lifted open strip by
\eqref{eq:factor-bound}. The $H^\infty$ maximum principle applied to
their almost everywhere boundary values gives
$\max\{\|D\|_{h_1},\|D^{-1}\|_{h_1}\}\leqslant e^\varepsilon$.

{
The singular values of $D$ lie in $[e^{-\varepsilon},e^\varepsilon]$,
so $\|D-(D^{-1})^*\|\leqslant e^\varepsilon-e^{-\varepsilon}$.
On the circle $z=z_0+\rho e^{it}$, where
$|\operatorname{Im}z_0|\leqslant h$ and $0<\rho<h_1-h$, the first
positive Fourier coefficient of $D-(D^{-1})^*$ is $\rho D'(z_0)$,
since $(D^{-1})^*$ is antiholomorphic. Letting $\rho\uparrow h_1-h$
gives
\begin{equation}\label{derivation estimate}
 \sup_{|\operatorname{Im}z|\leqslant h}\|D'(z)\|
 \leqslant \frac{e^\varepsilon-e^{-\varepsilon}}{h_1-h}
 \leqslant\frac{3\varepsilon}{h_1-h}.
\end{equation}
}

Let $U_0=D(0)(D(0)^*D(0))^{-1/2}\in K$ be the unitary matrix in the polar decomposition of $D(0)$.
Indeed, each defining involution fixes $D(0)$ and preserves
unitary and positive definite matrices, hence fixes its polar factors
by uniqueness. When $\det D(0)=1$, both factors have determinant one.
Since $H$ is Hermitian and commutes with $D(0)$, it also
commutes with $U_0$.
Since $e^{-2\varepsilon}I_d\leqslant D(0)^*D(0)
\leqslant e^{2\varepsilon}I_d$, we have
$\|D(0)-U_0\|\leqslant C\varepsilon$. By \eqref{derivation estimate},
integrating the derivative yields
\begin{equation}\label{eq:near}
 \sup_{\substack{|\operatorname{Im}z|\leqslant h,
                 |\operatorname{Re}z|\leqslant L}}
 \|D(z)-U_0\|
 \leqslant C_L\varepsilon
\end{equation}
for every fixed $L>0$.
By \eqref{eq:mult} and the periodicity of $A$,
$D(1)=VD(0)V^{-1}$,
which gives $\|[V,U_0]\|\leqslant C\varepsilon$.

{
Apply Lemma~\ref{lem:periodic} to $V,U_0,H$ with
$\gamma=C\varepsilon$. The resulting $\tilde V,\tilde U,X,Y$
commute with $H$ and satisfy
\begin{equation}\label{eq:log-commutator}
 \|[Y,U_0]\|+\|\tilde U-e^{-\alpha Y}U_0\|\leqslant C\gamma.
\end{equation}
}
Put $W(z)=e^{-zX}e^{-zY}$ and
$U=e^{-\alpha X}\tilde U\in K$, and set
\begin{equation}\label{eq:periodic}
 B(z)=F(z)^{-1}W(z)^{-1}.
\end{equation}
Since $V^p=e^{pY}\tilde V^p$ and $e^{pX}=\tilde V^p$ commutes with $Y$,
\[
 W(z+p)V^p=e^{-zX}e^{-pX}e^{-zY}\tilde V^p=W(z).
\]
Here $X$ and $Y$ need not commute.
For real $x$, we have $W(x)\in K$ and $B(x)\in\mathbb G$.

Since $X^*=-X$ and $Y^*=-Y$, we have
$\|e^{\pm zX}\|\leqslant e^{|\operatorname{Im}z|\|X\|}$
and $\|e^{\pm zY}\|\leqslant e^{|\operatorname{Im}z|\|Y\|}$.
Since $\|X\|\leqslant(d+1)\pi$ and
$\|Y\|\leqslant1$, we have
\begin{equation}\label{eq:period-norm}
 \max\{\|W\|_h,\|W^{-1}\|_h\}
 \leqslant e^{h(\|X\|+\|Y\|)}
 \leqslant e^{h((d+1)\pi+1)}.
\end{equation}
Since $[X,\tilde U]=0$, we have
$W(z+\alpha)U_0W(z)^{-1}-U
=e^{-(z+\alpha)X}(e^{-(z+\alpha)Y}U_0e^{zY}-\tilde U)e^{zX}$.
On the fundamental rectangle $0\leqslant\operatorname{Re}z\leqslant p$,
$|\operatorname{Im}z|\leqslant h$, we have
\[
 e^{-zY}U_0e^{zY}-U_0
 =-z\int_0^1 e^{-tzY}[Y,U_0]e^{tzY}\,dt .
\]
Thus \eqref{eq:log-commutator} gives
\begin{equation}\label{eq:period-error}
 \|W(z+\alpha)U_0W(z)^{-1}-U\|
 \leqslant C\bigl(\|[Y,U_0]\|+\|e^{-\alpha Y}U_0-\tilde U\|\bigr)
 \leqslant C\gamma .
\end{equation}
Since $D_B A=W(\cdot+\alpha)DW^{-1}$ is $p$-periodic,
\eqref{eq:near}, \eqref{eq:period-norm} and \eqref{eq:period-error}
give $\|D_B A-U\|_h\leqslant C\varepsilon$. Finally, \eqref{eq:periodic}, \eqref{eq:factor-bound}, and
\eqref{eq:period-norm} give
$m_h(B)\leqslant Cm_{h_0}(G)^{\beta_{\mathbb G}}$.
This proves \eqref{eq:forward} and \eqref{eq:simul}.
\end{proof}

\section{Dynamical applications}

In both applications, we equip the normalized summands with almost invariant metrics. In Corollary~\ref{cor:subcritical}, a vector is measured by adding up its squared lengths along the orbit. In Corollary~\ref{cor:fixed}, we measure the vector's projection onto a model summand using the given complex conjugacy. This second approach preserves quantitative information about the size of the conjugacy.

\subsection{From almost invariance to prescribed dilations}

Let $\alpha\in\R$, $0<h<h_0$ and
$A\in C_{h_0}^\omega(\T,\mathbb G)$.
Fix real numbers $\ell_1>\cdots>\ell_r$ with
multiplicities $d_j$ summing to $d$.
For Theorem~\ref{thm:normal}, $e^{\ell_j}$ are the distinct dilations. For
Corollary~\ref{cor:fixed}, $e^{\ell_j}$ are the distinct moduli
of the eigenvalues of $C$, with multiplicities $d_j$.
We use the period $p$ specified before
Theorem~\ref{thm:normal} with these values of $\ell_j$.

Suppose that a continuous invariant splitting
$\C^d=\bigoplus_jE_j(z)$ on
$\overline{\T_{h_0}}$ with $\dim E_j=d_j$ is given.
Write $P_j$ for its projections, $A_j(z)=A(z)|_{E_j(z)}$ and
$N_j=e^{-\ell_j}A_j$.
Given continuous positive definite Hermitian metrics
$Q_j$ on the $E_j$, let $G$ be their orthogonal sum, so that
\begin{equation}\label{eq:sum-metric}
 \|v\|_{G,z}^2=\sum_j\|P_j(z)v\|_{Q_j,z}^2.
\end{equation}
Then \eqref{eq:rates} is equivalent to
\begin{equation}\label{eq:metric-block-hyp}
 e^{-\delta}Q_j(z)
 \leqslant N_j(z)^*Q_j(z+\alpha)N_j(z)
 \leqslant e^\delta Q_j(z).
\end{equation}

\begin{lemma}\label{lem:block-metrics}
If \eqref{eq:metric-block-hyp} holds on
$\overline{\T_{h_0}}$ with sufficiently
small $\delta\geqslant0$, there exist
$B\in C_h^\omega(p\T,\mathbb G)$ and a normal $C\in\mathbb G$
with eigenvalue moduli $e^{\ell_j}$ of
multiplicities $d_j$ such that
\begin{equation}\label{eq:common-conclusion}
 \|D_B A-C\|_h\leqslant K_0\delta,\qquad
 m_h(B)\leqslant K_0m_{h_0}(G)^{\beta_{\mathbb G}}.
\end{equation}
\end{lemma}

\begin{proof}
By \eqref{eq:metric-block-hyp}, each $N_j(z)$ is
invertible, so $A(z)$ is invertible on $\overline{\T_{h_0}}$.
Take $\delta$ smaller than every nonzero number in the finite list
\[
 \ell_k-\ell_{k+1}\ (k<r),\qquad
 |\ell_i+\ell_j|\ (1\le i,j\le r),\qquad
 \frac{2}{d}\Big|\sum_j d_j\ell_j\Big|.
\]
We also take it below the threshold in Proposition~\ref{prop:relative}.
For $r\ge2$ set $E_k^+=\bigoplus_{i\le k}E_i$ and
$E_k^-=\bigoplus_{i>k}E_i$ for $0\le k\le r$.
Iterating \eqref{eq:metric-block-hyp} and using $G$-orthogonality gives
\begin{equation*}
 \frac{\|A_n(z)v\|}{\|v\|}
 \frac{\|u\|}{\|A_n(z)u\|}
 \leqslant m_{h_0}(G)^2
 e^{-n(\ell_k-\ell_{k+1}-\delta)}
\end{equation*}
for $1\leqslant k<r$, $n\geqslant1$,
$z\in\overline{\T_{h_0}}$,
$u\in E_k^+(z)\setminus\{0\}$ and
$v\in E_k^-(z)\setminus\{0\}$.
Iteration of \eqref{eq:metric-block-hyp} also gives
\begin{equation}\label{eq:block-intrinsic-subspaces}
 \begin{aligned}
 E_k^-(z)
 &=\left\{v\in\C^d:
 \lim_{n\to\infty}
 e^{-n(\ell_k+\ell_{k+1})/2}\|A_n(z)v\|=0\right\},\\
 E_k^+(z)
 &=\left\{v\in\C^d:
 \lim_{n\to\infty} e^{n(\ell_k+\ell_{k+1})/2}\|A_{-n}(z)v\|=0\right\}.
 \end{aligned}
\end{equation}
Thus $\C^d=E_k^+(z)\oplus E_k^-(z)$ is a dominated
splitting, implying that the subbundles $E_k^\pm$ are holomorphic in
$\T_{h_0}$ by \cite[Theorem~6.1]{ajs}
applied to the decompositions
$\C^d=E_k^+(z)\oplus E_k^-(z)$.
Since $E_j=E_j^+\cap E_{j-1}^-$, each $E_j$ is holomorphic and the projection $P_j$ is therefore holomorphic in $\T_{h_0}$.
If $A(x)$ is real for real $x$, \eqref{eq:block-intrinsic-subspaces}
gives $\overline{E_k^\pm(x)}=E_k^\pm(x)$, hence
$\overline{P_j(x)}=P_j(x)$.
When $r=1$ we simply take $P_1=I_d$.

To apply Proposition~\ref{prop:relative}, put
\begin{equation}\label{eq:normalization}
 R(z)=\sum_j e^{\ell_j}P_j(z),\qquad
 N(z)=A(z)R(z)^{-1}.
\end{equation}
We verify that $R(x)\in\mathbb G$ for $x\in\R$.
Since $R|_{E_j}=e^{\ell_j}I$, we have
$\det R=e^{\sum_jd_j\ell_j}>0$, which gives the conclusion for
$\GL(d,\C)$. For $\GL(d,\R)$, we also have
$\overline{R(x)}=R(x)$ because $\overline{P_j(x)}=P_j(x)$.
For $\SL(d,\F)$,
since $G$ is the orthogonal sum of the $Q_j$,
by \eqref{eq:metric-block-hyp} the fact $\det A=1$ gives
\begin{equation*}
 e^{-d\delta}
 \leqslant
 e^{-2\sum_jd_j\ell_j}
 \frac{\det G(x+\alpha)}{\det G(x)}
 \leqslant e^{d\delta}.
\end{equation*}
Taking logarithms and integrating over $x\in\T$, we obtain
$|\sum_jd_j\ell_j|\leqslant d\delta/2$.
Our choice of $\delta$ forces $\sum_jd_j\ell_j=0$, so $\det R=1$.
For the compact groups, $A_n(x)$ is unitary on the real circle.
Iteration and passage to the limit give $2|\ell_j|\le\delta$.
Taking $i=j$ in the list above shows that every $\ell_j$ vanishes.
Hence $R=I_d$.

For $\Sp(d,\R)$ and $\Sp(d,\C)$ let $[u,v]=u^TJv$, and for
$\HSp(d)$ let $[u,v]=u^*Jv$.
For $x\in\T$, $u\in E_i(x)$ and $v\in E_j(x)$,
iteration of \eqref{eq:metric-block-hyp} gives
\begin{equation*}
 |[u,v]|=|[A_n(x)u,A_n(x)v]|
 \leqslant m_{h_0}(G)\|u\|_{G,x}\|v\|_{G,x}
 e^{(\ell_i+\ell_j)n+\delta|n|}
 \qquad(n\in\Z).
\end{equation*}
If $\ell_i+\ell_j\ne0$, take
$\delta<|\ell_i+\ell_j|$.
Letting $n\to+\infty$ when $\ell_i+\ell_j<0$ and
$n\to-\infty$ when $\ell_i+\ell_j>0$, we obtain $[u,v]=0$.
Thus \eqref{eq:normalization} gives
$[R(x)u,R(x)v]=e^{\ell_i+\ell_j}[u,v]=[u,v]$.
In particular, nondegeneracy of $[\cdot,\cdot]$
implies that the nonzero $\ell_j$ occur in opposite pairs
of equal multiplicity.
This proves $R,N\in C_{h_0}^\omega(\T,\mathbb G)$
in all cases.

By orthogonality and invariance of the summands,
$GR=R^*G>0$ and $N(z)R(z)=R(z+\alpha)N(z)$.
Since $N|_{E_j}=N_j$, summing \eqref{eq:metric-block-hyp}
in \eqref{eq:sum-metric} gives

\begin{equation*}
 e^{-\delta}G(z)
 \leqslant N(z)^*G(z+\alpha)N(z)
 \leqslant e^\delta G(z)
 \qquad(z\in\overline{\T_{h_0}}).
\end{equation*}

Apply Proposition~\ref{prop:relative} to $N,R,G$
with $\varepsilon=\delta$.
By \eqref{eq:simul}, $B^{-1}RB=H$ and $[U,H]=0$.
Set $C=UH$. Then $D_B A=(D_B N)H$.
Thus $C\in\mathbb G$ is normal and $C^*C=H^2$.
Since $H$ is similar to $R$, $C$ has eigenvalue
moduli $e^{\ell_j}$ of multiplicities $d_j$, and
$\|H\|=e^{\ell_1}$. By \eqref{eq:forward},
\begin{equation*}
 \|D_B A-C\|_h
 \leqslant e^{\ell_1}\|D_B N-U\|_h
 \leqslant c\delta.
\end{equation*}
This proves \eqref{eq:common-conclusion}.
\end{proof}

The projections $P_j$ and hence $R$ and $N$ are one-periodic
even when a real subbundle with fibers
$E_j(x)\cap\R^d$ is nonorientable.
In the proof of Proposition~\ref{prop:relative},
Lemma~\ref{lem:periodic} is applied once to
the matrices $V,U_0,H$,
giving $B(z+p)=B(z)$ with $p\in\{1,2\}$.

\subsection{Metrics induced by a complex conjugacy}

\begin{lemma}\label{lem:pullback}
Let $C\in\GL(d,\C)$ be normal with eigenvalue moduli
$e^{\ell_j}$ of multiplicities $d_j$.
Assume that
$\widetilde B_\varepsilon\in
C_{h_0}^\omega(b\T,\GL(d,\C))$, $b\in\{1,2\}$, satisfies
\eqref{eq:fixed-input}
with $s=h_0$ and sufficiently small $\varepsilon\geqslant0$.
There is a continuous invariant splitting
$\C^d=\bigoplus_k E_k(z)$ on
$\overline{\T_{h_0}}$, with $\dim E_k=d_k$,
and there are metrics $Q_k$ on $E_k$  satisfying
\eqref{eq:metric-block-hyp} with
\begin{equation}\label{eq:pullback-bounds}
 \delta\leqslant c\varepsilon,\qquad
 m_{h_0}(G)
 \leqslant c
 m_{h_0}(\widetilde B_\varepsilon)^2.
\end{equation}
\end{lemma}

\begin{proof}

Let
$C_k=C|_{V_k}$ and $V_k=\ker(C^*C-e^{2\ell_k}I_d)$.
Denote by $\pi_k$ the orthogonal projection onto $V_k$.
Write $ D_\varepsilon(z)=\widetilde B_\varepsilon(z+\alpha)^{-1}
 A(z)\widetilde B_\varepsilon(z)=C+E_\varepsilon(z).$
By \eqref{eq:fixed-input},
$\|E_\varepsilon\|_{h_0}\leqslant\varepsilon$.
For $r\geqslant2$, $\C^d=\bigoplus_k V_k$
is a dominated splitting for $C$.
By \cite[Section~1.1]{ajs}, $D_\varepsilon$ has
a dominated splitting
$\C^d=\bigoplus_k W_k(z)$ for
$|\operatorname{Im}z|\leqslant h_0$, with
$W_k(z+b)=W_k(z)$ and $\dim W_k=d_k$.
Thus the subspaces $E_k(z)=\widetilde B_\varepsilon(z)W_k(z)$  form a dominated splitting
for $A$ whence $r\geqslant2$.
If $b=2$, the periodicity $A(z+1)=A(z)$ implies that
$\C^d=\bigoplus_k E_k(z+1)$ is also a dominated splitting
for $A$ with dimensions $d_k$, thus
uniqueness of dominated splitting \cite[Section~1.1]{ajs} gives
$E_k(z+1)=E_k(z)$.
Put $M_k(z)=\widetilde B_\varepsilon(z)^{-1}|_{E_k(z)}$
and $M_{kk}(z)=\pi_kM_k(z)$.
The estimate $\|w\|\leqslant2\|\pi_k w\|$ on $W_k(z)$
shows that $M_{kk}(z):E_k(z)\to V_k$ is an isomorphism.
On the cover, pull back the Euclidean metric by $M_{kk}$ to obtain
\begin{equation}\label{eq:gram-metric}
 Q_k^0=M_{kk}^*M_{kk},\qquad
 \langle Q_k^0(z)v,v\rangle=\|\pi_kM_k(z)v\|^2.
\end{equation}

For $v\in E_k(z)$ we have
$\|M_k(z)v\|\leqslant2\|M_{kk}(z)v\|$.
The conjugacy identity on $E_k(z)$ gives
$D_\varepsilon(z)M_k(z)=M_k(z+\alpha)A_k(z)$.
Applying $\pi_k$ to this identity and dividing by
$e^{\ell_k}$ gives
\begin{equation*}
\|M_{kk}(z+\alpha)N_k(z)v
       -e^{-\ell_k}C_kM_{kk}(z)v\|=e^{-\ell_k}
 \|\pi_k E_\varepsilon(z)M_k(z)v\| \leqslant c\varepsilon\|M_{kk}(z)v\|.
\end{equation*}
Since $e^{-\ell_k}C_k$ is unitary, the triangle
inequality and \eqref{eq:gram-metric} give
\begin{equation}\label{N preserve Q}
 e^{-c\varepsilon}Q_k^0(z)
 \leqslant N_k(z)^*Q_k^0(z+\alpha)N_k(z)
 \leqslant e^{c\varepsilon}Q_k^0(z).
\end{equation}

Let $P_k(z)$ be the projection onto $E_k(z)$ along
$\bigoplus_{i\ne k}E_i(z)$.
Define $G^0\in C_{h_0}(b\T,\GL(d,\C))$ by
\eqref{eq:sum-metric} with $Q_k=Q_k^0$.
For $v\in\C^d$ and
$w=\widetilde B_\varepsilon(z)^{-1}v$ we have
$M_k(z)P_k(z)v=\Pi_k(z)w$.
By \eqref{eq:gram-metric},
\begin{equation*}
 (4r)^{-1}\|w\|^2
 \leqslant\sum_k\|\pi_k\Pi_k(z)w\|^2
 =\|v\|_{G^0,z}^2
 \leqslant4r\|w\|^2,
\end{equation*}
where the lower bound follows from $w=\sum_k\Pi_k(z)w$.
Finally set $G(z)=G^0(z)\#G^0(z+1)$.
Since $E_k(z+1)=E_k(z)$, the $E_k(z)$ are orthogonal
for $G^0(z)$ and $G^0(z+1)$.
By \eqref{eq:mean} and \eqref{eq:mean-id}, they are also
orthogonal for $G(z)$, with
$G(z)|_{E_k(z)}=Q_k^0(z)\#Q_k^0(z+1)$.
Since $b\in\{1,2\}$, we have $G^0(z+2)=G^0(z)$,
so \eqref{eq:mean-id} gives $G(z+1)=G(z)$.
Since $N_k(z+1)=N_k(z)$, \eqref{N preserve Q},
\eqref{eq:mean-id} and Lemma~\ref{lem:mean-monotonicity}
show that $Q_k=G|_{E_k}$ satisfies
\eqref{eq:metric-block-hyp} with $\delta=c\varepsilon$.
The displayed norm comparison gives
$m_{h_0}(G^0)\leqslant4r\,m_{h_0}(\widetilde B_\varepsilon)^2$.
By Lemma~\ref{lem:mean-monotonicity},
$m_{h_0}(G)\leqslant m_{h_0}(G^0)$.
This proves \eqref{eq:pullback-bounds}.
\end{proof}

\begin{proof}
[Proof of Theorem~\ref{thm:normal}]
Assume \textup{(1)}.
Choose $h_n\uparrow h_0$ and apply Lemma~\ref{lem:block-metrics} in $\mathbb T_{h_n}$, we have
$B_n\in C_{h_n}^\omega(p\T,\mathbb G)$ and a normal
$C_n\in\mathbb G$ with eigenvalue moduli $e^{\ell_j}$
of multiplicities $d_j$, such that
$\|D_{B_n}A-C_n\|_{h_n}<1/n$.
Since $C_n$ is normal,
$\|C_n\|=e^{\ell_1}$ and $\|C_n^{-1}\|=e^{-\ell_r}$.
Thus $\{C_n:n \geq 1\}$ is bounded and every limit point is invertible.
Since $\mathbb G$ is closed in $\GL(d,\C)$,
$(C_n)$ has compact closure in $\mathbb G$.
After passing to a subsequence, $C_n\to C_*\in\mathbb G$.
For every $0<h<h_0$, we have $h<h_n$ for all $n$,
and
$\|D_{B_n}A-C_*\|_h
\leqslant1/n+\|C_n-C_*\|\to0$.
This proves assertion \textup{(2)}.

Conversely, suppose \textup{(2)} holds.
By Lemma~\ref{lem:pullback} and the iteration of
\eqref{eq:metric-block-hyp} , the eigenvalue
moduli of $C_*$ are $e^{\ell_j}$ with multiplicities $d_j$.
On each $\overline{\T_h}$, $0<h<h_0$,
Lemma~\ref{lem:pullback} gives \eqref{eq:metric-block-hyp}
with arbitrarily small $\delta$.
For $r\geqslant2$, the dominated splitting with dimensions
$d_j$ is unique \cite[Section~1.1]{ajs}, so the $E_j$ are
independent of $\delta$.
For $r=1$, take $E_1=\C^d$.
For each $|y|\leqslant h$, iteration of
\eqref{eq:metric-block-hyp} and uniform equivalence of $G_\delta$
with the Euclidean metric bound all Lyapunov exponents of
$x\mapsto A_j(x+iy)$ between $\ell_j-\delta/2$ and
$\ell_j+\delta/2$.
Letting $\delta\downarrow0$ shows that they all equal
$\ell_j$.
This proves \textup{(1)} and constancy of the spectrum throughout
the strip.
\end{proof}

\subsection{Proof of Corollary~\ref{cor:subcritical}}

\begin{proof}
By \eqref{eq:all-accelerations} all the functions $L^{k}\bigl(\alpha,A(\cdot+iy)\bigr)$ are constant through $y\in(-h_0,h_0)$.
In particular,
$L^d(y)=\int_\T\log|\det A(x+iy)|\,dx$ is constant.
Since Jensen's formula implies that a zero of $\det A$
in $\T_{h_0}$ would
produce a jump of at least $2\pi$ in
the slope of $L^d$, we have $A$ is invertible on $\T_{h_0}$.
For each $1\leqslant k<r$, by \cite[Theorem~1.2]{ajs} the constancy of the $L^j$ gives a dominated splitting
$\C^d=E_k^+(z)\oplus E_k^-(z)$ with
$\dim E_k^+(z)=\sum_{i=1}^k d_i$.
By \cite[Theorem~6.1]{ajs}, the $E_k^\pm$ are holomorphic
in $\T_{h_0}$.
Put $E_0^-=E_r^+=\C^d$ and
$E_j=E_j^+\cap E_{j-1}^-$ for $1\leqslant j\leqslant r$.
These intersections give a holomorphic dominate  splitting
$\C^d=\bigoplus_j E_j(z)$, with $\dim E_j=d_j$.

Denote by $P_j(z)$ the projection onto $E_j(z)$
along $\bigoplus_{i\ne j}E_i(z)$.
For real cocycles, $\overline{P_j(x)}=P_j(x)$
for $x\in\T$ by uniqueness.
If $r=1$, take $P_1=I_d$.

Fix $0<h_1<h_0$.
Identify $\overline{\T_{h_1}}$ with
$\T\times[-h_1,h_1]$ using $z=x+iy$.
The translation is $(x,y)\mapsto(x+\alpha,y)$.
Since $\alpha\notin\Q$, its ergodic invariant probability measures
are exactly $\mu_y=dx\otimes\delta_y$, $|y|\leqslant h_1$,
where $dx$ is normalized Lebesgue measure on $\T$
and $\delta_y$ is the Dirac measure at $y$.
All exponents of $A_k=A|_{E_k}$ for each such measure equal $\ell_k$.
Hence the variational principle of Bochi and Navas
\cite[(1.1)]{bn}, applied to the underlying real bundle, gives
$\sup_\mu L_{\max}(A_k,\mu)=\ell_k$ and $
 \inf_\mu L_{\min}(A_k,\mu)=\ell_k,$
where $\mu$ ranges over the ergodic invariant
probabilities on $\overline{\T_{h_1}}$.
Thus $N=e^{-\ell_k}A_k$ has uniform subexponential growth, which implies that  the series
$Q_{k,\varepsilon}(z)=\sum_{n\in\Z}e^{-\varepsilon|n|}N_n(z)^*N_n(z)$ converges uniformly on $\overline{\T_{h_1}}$ for all $\varepsilon>0$. \footnote{Here the norms and adjoints on the fibers of $E_k$ are
induced by the Euclidean metric,} Hence $Q_k$ is a continuous Hermitian metric on $E_k$. 
By \eqref{eq:cocycle},
\begin{equation*}
 N(z)^*Q_k(z+\alpha)N(z)
 =\sum_{n\in\Z}e^{-\varepsilon|n-1|}N_n(z)^*N_n(z).
\end{equation*}
Since $\bigl||n-1|-|n|\bigr|\leqslant1$, the shift changes each
weight by a factor in $[e^{-\varepsilon},e^\varepsilon]$.
This proves \eqref{eq:metric-block-hyp}
with $\delta=\varepsilon$.

Define $G$ by \eqref{eq:sum-metric} using the $Q_k$.
By \eqref{eq:metric-block-hyp}, $G$ satisfies
\eqref{eq:rates} on $\overline{\T_{h_1}}$
with $\delta=\varepsilon$.
Since $\varepsilon>0$ and $0<h_1<h_0$ are arbitrary,
condition \textup{(1)} of Theorem~\ref{thm:normal} holds.
Theorem~\ref{thm:normal} gives the conclusion.

\end{proof}

Under the hypotheses of Conjecture~\ref{conj:you},
\eqref{eq:acceleration} gives
$\partial_y^+L^j(0)=\partial_y^-L^j(0)=0$
for $1\leqslant j\leqslant d$.
By \cite[Theorem~1.3]{ajs}, there is $\rho>0$ such that
each $L^j$ is affine on both $(-\rho,0)$ and $(0,\rho)$.
Hence $L^j(y)=L^j(0)$ for $|y|<\rho$.
Corollary~\ref{cor:subcritical} applies
on $\T_\rho$.

\subsection{Proof of Corollary~\ref{cor:fixed}}

\begin{proof}
Let $\ell_k$ be the distinct logarithms of the eigenvalue
moduli of $C$ with multiplicities $d_k$.
Without loss of generality, we may assume
that $C=\bigoplus_{k=1}^r C_k$ is diagonal with
$C_k^*C_k=e^{2\ell_k}I_{d_k}$. Then
Lemma~\ref{lem:pullback} applied on
$\overline{\T_s}$ gives $\delta\leqslant c\varepsilon$ and
$m_s(G)\leqslant c\,m_s(\widetilde B_\varepsilon)^2$.
Lemma~\ref{lem:block-metrics}
with strip widths $h<s$ and distortion $c\varepsilon$
now gives \eqref{eq:fixed-output}, including exact reduction
when $\varepsilon=0$.
\end{proof}

\begin{remark}
If $C$ in \eqref{eq:fixed-input}
is unitary, then $r=1$, $\ell_1=0$ and $E_1=\C^d$.
The pullback metric
$Q=(\widetilde B_\varepsilon^{-1})^*
\widetilde B_\varepsilon^{-1}$
satisfies
$m_s(Q)\leqslant m_s(\widetilde B_\varepsilon)^2$
and has distortion at most $4\varepsilon$.
For $b=1$, set $G=Q$; for $b=2$, set
$G(z)=Q(z)\#Q(z+1)$, as in the proof of
Theorem~\ref{thm:metric}\textup{(1)}.
Then $G$ is one-periodic, has distortion at most $4\varepsilon$
and satisfies $m_s(G)\leqslant m_s(Q)$.
Theorem~\ref{thm:metric}\textup{(2)} then gives
\eqref{eq:fixed-output} with $p=\chi(\mathbb G)$.
The unitary matrix $C$ may depend on $\varepsilon$.
\end{remark}

\begin{remark}
Let $D=\operatorname{diag}(2,1/2)$. The matrices
\begin{equation*}
 A(x)=R_{\pi(x+\alpha)}DR_{\pi x}^{-1},
 \qquad
 \widetilde B(x)=e^{\pi ix}R_{\pi x}
\end{equation*}
are both $1$-periodic since
$R_{\pi(x+1)}=-R_{\pi x}$.
We have $A(x)\in\SL(2,\R)=\Sp(2,\R)$ for real $x$ and
$D_{\widetilde B}A=e^{-\pi i\alpha}D$.
Here $R(x)=R_{\pi x}DR_{\pi x}^{-1}$
and the normalized cocycle
$N(x)=A(x)R(x)^{-1}
=R_{\pi(x+\alpha)}R_{\pi x}^{-1}=R_{\pi\alpha}$
is already constant.
The unstable line bundle with fibers
$R_{\pi x}\R e_1$ is nonorientable,
whereas the unstable line bundle
of any sufficiently small perturbation of a real
hyperbolic constant is orientable.
Since a $1$-periodic real conjugacy preserves orientability,
no sequence of such conjugacies can give
almost reduction to a real hyperbolic constant.
The frame $R_{\pi x}$ gives an exact reduction
to $D$ on $2\T$.
\end{remark}
\subsection{Proof of Proposition~\ref{prop:prescribed-metric}}
Write $L(y)=L(\alpha,A(\cdot+iy))$ and measure angles in radians.
For a real matrix $X=\left(\begin{smallmatrix}
X_{11}&X_{12}\\ X_{21}&X_{22}
\end{smallmatrix}\right)$, write its skew-symmetric part as
\[
 \frac{X-X^\top}{2}=\ell(X)J,\qquad
 J=\begin{pmatrix}0&-1\\1&0\end{pmatrix},\qquad
 \ell(X)=-\tfrac12\operatorname{tr}(JX)
        =\tfrac12(X_{21}-X_{12}).
\]
Since rotations commute with $J$, we have
$\ell(R^{-1}XR)=\ell(X)$ for every $R\in\mathrm{SO}(2)$.

\begin{lemma}\label{lem:metric-first-variation}
Under the hypotheses of Proposition~\ref{prop:prescribed-metric},
allowing arbitrary degree, put
\[
 F(x)=G(x)^{1/2},\qquad
 a(x)=\ell\big(F(x)A(x)^{-1}A'(x)F(x)^{-1}\big).
\]
Then $L(0)=0$, $a\in L^1(\mathbb T)$ and
\begin{equation}\label{eq:metric-first-variation}
 L'_+(0)\le\left|\int_{\mathbb T}a(x)\,dx\right|,
 \qquad \int_{\mathbb T}a(x)\,dx=2\pi\deg A .
\end{equation}
\end{lemma}

\begin{proof}
The matrices $R_n(x)=F(x+n\alpha)A_n(x)F(x)^{-1}$ are rotations a.e.
Since $\|F^{-1}\|^2=\|F\|^2\le\operatorname{tr}G$, this gives
$L(0)=0$ and $a\in L^1$. Moreover,
\[
 \left.\partial_y\big(A(x+iy)^*G(x+\alpha)A(x+iy)\big)\right|_{y=0}
 =2i a(x)J.
\]
Only $A$ is differentiated. The product rule and rotation
invariance of $\ell$ give
\begin{equation}\label{eq:metric-angular-sum}
 E_n(x)=F(x)A_n(x)^{-1}A_n'(x)F(x)^{-1},\qquad
 \ell(E_n(x))=\sum_{j=0}^{n-1}a(x+j\alpha).
\end{equation}
For fixed $n$ let $M_{n,y}(x)=F(x+n\alpha)A_n(x+iy)F(x)^{-1}$.
The endpoint factors change the integrated logarithmic norm by at most
$2\int\log\|F\|$, independently of $n$. Hence subadditivity in this
frame gives $nL(y)\le\int\log\|M_{n,y}\|$. Now
\[
 R_n^{-1}M_{n,y}
 =F(x)A_n(x)^{-1}A_n(x+iy)F(x)^{-1}
 =I+iyE_n(x)+O_{n,x}(y^2).
\]
The Hermitian part of $iE_n$ is $i\ell(E_n)J$. Thus
$|y|^{-1}\log\|M_{n,y}\|\to|\ell(E_n)|$, with the quotient bounded
by $C_n\|F(x)\|^2$ by the first equality. Dominated convergence and
the $L^1$ ergodic theorem give
\[
 L'_+(0)\le \frac1n\int_{\mathbb T}|\ell(E_n)|\,dx
 \ \longrightarrow\ \left|\int_{\mathbb T}a\,dx\right|.
\]

Write $R=R_1$ and $p(M)=\tfrac12\operatorname{tr}M+i\ell(M)$.
Since $p(UM)=p(MU)=p(U)p(M)$ for rotations $U$, polar decomposition
gives $\operatorname{wind}p(A)=\deg A$. Put
\[
 u(x)=\frac{p(A(x))}{p(R(x))},\qquad
 v_s(x)=p\bigl(F(x)F(x+s)^{-1}\bigr).
\]
Both have real part at least one. Indeed, $R^\top A=
(R^\top F(x+\alpha)^{-1}R)F(x)$, and the product of two positive
definite unimodular matrices has trace at least two.

For $P=F(x+\alpha)$ and $Q=F(x+s)^{-1}$, direct multiplication gives
\[
 Z_s=\frac{p(PA(x+s)Q)}{p(A(x+s))}
     =\frac{v_s(x+\alpha)}{u(x+s)},\qquad
 W_s=\frac{p(PA(x)Q)}{p(A(x))}
     =\frac{v_s(x)}{u(x)} .
\]
The principal logarithms split, so translation invariance gives
\begin{equation}\label{eq:metric-translation}
 \int_{\mathbb T}(\log Z_s-\log W_s)\,dx=0 .
\end{equation}
Here $v_s\in L^1$ and $u$ is bounded. Both quotients stay at distance
at least $\|u\|_\infty^{-1}$ from $(-\infty,0]$, since
$|v+tu|\ge1$ for $t\ge0$ and $\Re u,\Re v\ge1$.

Only $A$ varies in the difference $Z_s-W_s$. Since $Q\to F^{-1}$
in $L^2$ and $p(R E_1)=ia\,p(R)$, H\"older's inequality gives
\[
 Z_s,W_s\to u^{-1},\qquad
 \frac{Z_s-W_s}{s}\to\frac1u\left(ia-\frac{p(A')}{p(A)}\right)
 \quad\text{in }L^1.
\]
Put $c=\|u\|_\infty^{-1}$. The divided difference of the principal
logarithm is uniformly bounded here. For $|Z_s-W_s|<c/2$, integrate
$1/z$ along the segment. Otherwise use
$|\log|Z_s|-\log|W_s||\le c^{-1}|Z_s-W_s|$ and the bound $2\pi$
on the difference of the arguments. This divided difference tends
to $u$ in measure. Its product with $(Z_s-W_s)/s$ therefore
converges in $L^1$, by the $L^1$ convergence just proved.
Dividing \eqref{eq:metric-translation} by $s$ and taking the limit yields
\[
 i\int_{\mathbb T}a\,dx
 =\int_{\mathbb T}\frac{p(A')}{p(A)}\,dx=2\pi i\deg A .\qedhere
\]
\end{proof}

As $\deg A=0$, Lemma~\ref{lem:metric-first-variation} gives
$L(0)=0$. By evenness and Avila's quantization of acceleration
\cite[Theorem~5]{avila-global}, we have
$L(y)=0$ for $|y|<r$.  It follows that $\|A_n\|_{2h}\le e^{o(|n|)}$ for  $0<2h<r$. 
Fix $\varepsilon>0$ and put
\[
 w_n=\frac{e^{-\varepsilon|n|}}
 {\sum_{j\in\mathbb Z}e^{-\varepsilon|j|}},\qquad
 C_\varepsilon=\sum_{n\in\mathbb Z}w_n\|A_n\|_{2h}^2<\infty .
\]
Let $(\rho_\delta)_{\delta>0}$ be a smooth approximate identity
on $\T$ and put $S_\delta=\rho_\delta*G$. Each $S_\delta$ is
continuous, real symmetric and positive definite, and
$S_\delta\to G$ in $L^1(\T)$ as $\delta\downarrow0$.
For $z=x+iy$, set
\[
 H_\delta(z)=\sum_{n\in\mathbb Z}w_n
 A_n(z)^*S_\delta(x+n\alpha)A_n(z),\qquad
 P_\delta(z)=\frac{H_\delta(z)}{\sqrt{\det H_\delta(z)}} .
\]
The series converges uniformly. Under pullback, the weights shift by one, placing both logarithmic eigenvalues relative to $H_\delta$ in $[-\varepsilon,\varepsilon]$. Because $\det A=1$, normalization amounts to subtracting their mean, which leaves both values in the same interval. Hence $P_\delta$ satisfies \eqref{eq:prescribed-distortion}.

On the real circle every pullback of $G$ equals $G$ a.e. Hence
\[
 \|H_\delta|_{\mathbb T}-G\|_{L^1}
 \le C_\varepsilon\|S_\delta-G\|_{L^1}
 \longrightarrow0\qquad(\delta\downarrow0).
\]
Concavity of $\det^{1/2}$ gives $\det S_\delta\ge1$ and then
$\det H_\delta\ge1$. Consequently $0<P_\delta\le H_\delta$.
The restrictions of $P_\delta$ converge in measure to $G$ and are
uniformly integrable, hence converge in $L^1$. Choose $\delta$
so that $G_\varepsilon=P_\delta$ satisfies
$\|G_\varepsilon|_{\T}-G\|_{L^1(\T)}\le\varepsilon$. If $G$ is continuous, taking
$S_\delta=G$ gives equality on the real circle. 
Then one can apply Theorem~\ref{thm:metric}\textup{(2)}  to finish the proof.
\qed

\subsection{Proof of Proposition~\ref{prop:one-line-rigidity}}
\label{sec:one-line-proof}

\begin{proof}
Assume \textup{(i)}. Since $A_h$ is symplectic,
$\mathcal S_J(H)=J^{-1}H^{-\top}J$ is invariant as well.
The least $c(x)$ for which $\mathcal S_J(H)(x)\le c(x)H(x)$
is unchanged by $x\mapsto x+\alpha$, hence equals a constant $c$ a.e.
By Lemma~\ref{lem:mean-monotonicity},
\[
 P=H\mathbin{\#}\mathcal S_J(H)\le\sqrt c\,H.
\]
Thus $P\in L^1$. By \eqref{eq:mean-id}, $P$ is invariant and
$\mathcal S_J(P)=P$, since $\mathcal S_J$ interchanges the two
factors. In particular, $P$ is symplectic.

Prescribe $P$ on the upper boundary of $\widetilde{\T}_h$ and
$\overline P$ on the lower boundary. As in Lemma~\ref{lem:factor},
pass to the disk, using $\zeta=\tanh(\pi z/(4h))$. On each boundary
line $|d\zeta/dz|$ decays exponentially as $|\Re z|\to\infty$, so
the periodic data are integrable on the unit circle. Since
$\det P=1$, Theorem~\ref{thm:disk-spectral} gives a holomorphic
factor $S$ with these boundary Gram matrices, $S(0)>0$ and
$\det S(0)=1$.

In disk coordinates $S\in H^2$, so $W=SJS^\top\in H^1$.
On either boundary, writing $Q=S^*S$, we have
\[
 W^*W=\overline S J^{-1}QJ S^\top
      =\overline S Q^{-\top}S^\top=I.
\]
The Poisson bound gives $\|W\|\le1$. Since $\det W(0)=1$,
$W(0)$ is unitary and the maximum principle gives $W\equiv W(0)$.
Now $W(0)J^{-1}$ is unitary and is a product of two positive
definite matrices. Its spectrum is positive, so it equals $I$.
Hence $S$ is symplectic and $S^{-1}\in H^2$.

By reflection, periodicity and invariance, respectively, the matrices
\[
 \overline{S(\bar z)},\qquad S(z+1),\qquad S(z+\alpha)A(z)
\]
have the same boundary Gram matrices as $S$. Each such matrix $T$
and its inverse belong to $H^2$ in disk coordinates, since horizontal
translations act by disk automorphisms and $A^{\pm1}$ are bounded.
Both $TS^{-1}$ and $ST^{-1}$ belong to $H^1$ with unitary boundary
values. The Poisson bound makes both contractive, so $TS^{-1}$
is unitary throughout the strip and hence constant. Positivity at zero gives
$\overline{S(\bar z)}=S(z)$, and we obtain
\[
 S(z+1)=VS(z),\qquad S(z+\alpha)A(z)=US(z),\qquad U,V\in K.
\]
Periodicity of $A$ gives $UV=VU$. Since $K\simeq\U(d/2)$,
simultaneous diagonalization gives $V=e^X$ with
$X\in\operatorname{Lie}(K)$ commuting with $U$.
Thus $F(z)=e^{-zX}S(z)$ is one-periodic and satisfies
\eqref{eq:one-line-reduction} with $R=e^{-\alpha X}U$.
The Poisson integral of the boundary trace $\operatorname{tr}Q$
majorizes $\operatorname{tr}(S^*S)$. Its horizontal mean is
$\int_\T\operatorname{tr}P$ at every height, since the two
boundary means agree. As $e^{-zX}$ is bounded on the strip,
$F\in H^2(\T_h)$. Conversely, the upper $L^2$ boundary value
$F_h$ in \textup{(ii)} is symplectic a.e. Taking boundary values
in \eqref{eq:one-line-reduction} gives \textup{(i)} with $H=F_h^*F_h$.

If $C$ is measurable and $C(\cdot+\alpha)AC^{-1}=R'\in K$ a.e.,
then $B=CF^{-1}$ satisfies
\[
 B(x+\alpha)=R'B(x)R^{-1}\qquad\text{a.e.}
\]
Its norm is constant a.e.\ by ergodicity. In eigenbases of $R'$
and $R$, each nonzero entry is an eigenfunction of the irrational
rotation, hence a single Fourier mode. Thus $B$ is a trigonometric
polynomial and $C=BF\in H^2(\T_h)$ up to a null set.
Finally, the positive symplectic square root
$B=(F^{-\top}GF^{-1})^{1/2}$ on $\T$ satisfies the same equation
with $R'=R$. Replacing $F$ by $BF$ gives the prescribed Gram matrix.
\end{proof}

\section*{Acknowledgements}
We would like to thank J. You and R. Krikorian for useful discussions.  Q.Z.
was supported by NSFC grant (12531006, 12526201) and Nankai Zhide Foundation.

\section*{AI statement}

We used ChatGPT 5.6 to help develop some of the ideas in this paper
and to search the literature. After several rounds of discussion,
ChatGPT drew our attention to the crucial paper of Bochi and Navas
\cite{bn}, whose Theorem~1.5(a) may be viewed as a $C^0$ almost
reduction to isometries. Once we became aware of their work, much of what followed seemed quite natural. Taking the positive square root of a
metric in the continuous setting naturally gave way, in the
analytic setting, to finding a holomorphic factor $F$ such that
$G=F^*F$ on the boundary of the strip. ChatGPT led us to the
classical papers of Wiener and Masani \cite{wm1,wm2}. To make the proof elegant,  
further discussions on how to preserve the structure group led us
to realize that Bochi and Navas \cite{bn} had already made implicit use of
the geometric mean. ChatGPT pointed us
to a particularly useful reference on the subject
\cite{bhatia}.

We were particularly pleased with the elegant proof of
Lemma~\ref{lem:block-metrics} suggested by ChatGPT 6.3. Our original
proof relied on choosing analytic frames adapted to the invariant
splitting and reducing each block to the zero Lyapunov exponent
case. This was rather cumbersome, especially in the symplectic
and Hermitian-symplectic cases, as we had experienced in
\cite{wxz,lxz}. ChatGPT showed us how a judicious choice of
metric could dispense with these frames altogether.

We also used ChatGPT to assist with editing the manuscript and
reviewing the proofs. We take full responsibility for the content
of this paper.

\begingroup
\linespread{0.955}\selectfont

\endgroup

\end{document}